\documentclass[letterpaper]{article} %
\usepackage{aaai2027}  %
\usepackage[hyphens]{url}  %
\usepackage{graphicx} %
\usepackage{natbib}  %
\usepackage{caption} %
\usepackage{graphicx}
\usepackage{mathtools}
\usepackage[ruled,noend,linesnumbered]{algorithm2e}
\usepackage{etoolbox}
\makeatletter
\patchcmd{\@algocf@start}{-1.5em}{0pt}{}{}
\makeatother

\usepackage{amsthm}
\usepackage{thmtools}
\usepackage[capitalise]{cleveref}

\theoremstyle{definition}
\newtheorem{definition}{Definition}[section]
\newtheorem{example}[definition]{Example}
\theoremstyle{plain}
\newtheorem{theorem}[definition]{Theorem}
\newtheorem{lemma}[definition]{Lemma}
\theoremstyle{remark}

\crefname{definition}{Def.}{Defs.}
\crefname{example}{Ex.}{Exs.}
\crefname{theorem}{Thm.}{Thms.}
\crefname{lemma}{Lem.}{Lems.}
\crefname{remark}{Rem.}{Rems.}
\crefname{section}{Sec.}{Secs.}
\crefname{appendix}{App.}{Apps.}
\crefname{algorithm}{Alg.}{Algs.}

\usepackage[dvipsnames,table]{xcolor}
\definecolor{bluegray}{rgb}{0.5, 0.65, 0.85}
\definecolor{pastelgreen}{HTML}{58bc82}
\definecolor{greengray}{rgb}{0.5, 0.85, 0.65}
\definecolor{sandstone}{rgb}{0.8, 0.6, 0.2}
\definecolor{ruby}{HTML}{D81E5B}
\definecolor{teal}{HTML}{0E6C6B}
\definecolor{cyan}{HTML}{08B2E3}
\definecolor{purple}{HTML}{52489C}
\definecolor{scblue}{HTML}{1F73A9}
\definecolor{scgray}{HTML}{656A6D}
\definecolor{scred}{HTML}{DA2C38} %

\usepackage{anyfontsize}
\usepackage{textcomp}

\usepackage{amssymb}
\usepackage{url}
\usepackage{csquotes}
\usepackage{longtable}

\usepackage{etoolbox}

\newenvironment{proofsketch}{%
  \proof}{\endproof}

\makeatletter
\pretocmd{\thmt@rst@storecounters}{\Hy@SaveLastskip}{}{}
\apptocmd{\thmt@rst@storecounters}{\Hy@RestoreLastskip}{}{}
\makeatother

\usepackage{mdframed}

\usepackage{paralist}

\usepackage{graphicx}

\usepackage{adjustbox}
\usepackage{varwidth}

\usepackage{subcaption}

\usepackage{nicefrac}
\usepackage{underscore}
\usepackage{booktabs}
\usepackage{multirow}

\usepackage[english]{babel}

\usepackage{listings}

\lstdefinelanguage{Julia}{
  keywords={
    abstract, baremodule, begin, break, catch, const, continue,
    do, else, elseif, end, export, finally, for, function,
    global, if, import, let, local, macro, module, mutable,
    primitive, quote, return, struct, try, using, while,
    where, true, false
  },
  sensitive=true,
  morecomment=[l]{\#},
  morestring=[b]",
  morestring=[b]'
}

\lstdefinestyle{aaai-julia}{
  language=Julia,
  basicstyle=\ttfamily\scriptsize,
  numbers=left,
  numberstyle=\ttfamily\scriptsize,
  numbersep=8pt,
  frame=single,
  xleftmargin=2.8em,
  framexleftmargin=0pt,
  framexrightmargin=0pt,
  columns=fullflexible,
  keepspaces=true,
  showstringspaces=false,
  breaklines=true,
  breakatwhitespace=false,
  tabsize=4,
  aboveskip=0.75em,
  belowskip=0.75em,
  captionpos=b,
  literate=
    {λ}{{$\lambda$}}1
    {α}{{$\alpha$}}1
    {∈}{{$\in$}}1
}

\usepackage{tikz, pgf, tikz-cd}
\usetikzlibrary{automata, positioning, shapes.geometric, shapes.symbols, patterns, fit, backgrounds}
\tikzset{elliptic state/.style={draw,ellipse}}
\tikzstyle{block} = [rectangle, draw,
    text width=2.5cm, text centered, rounded corners, minimum height=4em]
\tikzstyle{decision} = [diamond, draw,
    text width=1.5cm, text badly centered, inner sep=2pt]

\tikzset{every state/.style={inner sep=0pt, minimum size=15pt}}
\tikzset{pMC/.style={node distance=1.4cm, on grid, auto, initial text=,every label/.style={font=\footnotesize}}}

\usepackage{pgfplots}
\pgfplotsset{compat=newest}
\usepgfplotslibrary{groupplots}
\usepgfplotslibrary{polar}
\usepgfplotslibrary{statistics}
\usepgfplotslibrary{fillbetween}

\usepackage{pifont}

\newcommand{\R}{\mathbb{R}}

\usepackage{xspace}

\usepackage{menukeys}

\newcommand{\Distr}{\Delta}

\usepackage{scalerel}
\newcommand\shieldbase{%
  \tikz[baseline=0.2ex] \draw[semithick]
    (0,1.75ex) -- (0,0.75ex)
    arc [radius=0.75ex, start angle=-180, end angle=0]
    -- (1.5ex,1.75ex) -- cycle;%
}
\DeclareRobustCommand\shield{%
  \mathord{\scalerel*{\shieldbase}{\bigcirc}}%
}

\newcommand{\ensuremathspace}[1]{\ensuremath{#1}\xspace}
\newcommand{\mathsymbol}[2]{ \newcommand{#1}{\ensuremathspace{#2}} }

\newcommand{\M}{\mathcal{M}}
\newcommand{\A}{\mathcal{A}}
\newcommand{\B}{\mathcal{B}}
\mathsymbol{\sinit}{s_{0}}
\mathsymbol{\Act}{\mathrm{Act}}
\mathsymbol{\SafeAct}{\mathrm{Act^{Safe}}}
\mathsymbol{\act}{\alpha}
\mathsymbol{\mpm}{\mathcal{P}}
\mathsymbol{\mdp}{\mathcal{M}}
\mathsymbol{\mdpT}{(S,\sinit,\Act,\mpm)}
\mathsymbol{\mcT}{(S,\sinit,\mpm)}
\mathsymbol{\unitinterval}{[0,1]}

\newcommand{\sched}[1][]{\ensuremathspace{ \pi_{#1} }}
\mathsymbol{\schedopt}{\sched[]^{*}}

\mathsymbol{\imc}{\mdp^{\sched}}

\newcommand{\stratp}{\pi_{P}}
\newcommand{\stratn}{\pi_{N}}

\renewcommand{\Pr}{\mathrm{Pr}}

\newcommand{\supp}{\mathit{supp}}
\newcommand{\E}{\mathbb{E}}

\newcommand{\T}{\mathcal{T}}

\newcommand{\Safe}{\mathrm{Safe}}

\mathsymbol{\shieldSafe}{\shield_{\Safe}}
\mathsymbol{\shieldMemoryless}{\shield_{ML}}

\makeatletter
\newlength{\customcommentwidth}

\newcommand{\customcomment}[2]{%
  \begingroup
  \if@twocolumn
    \if@firstcolumn
      \setlength{\customcommentwidth}{%
        \dimexpr 1in+\oddsidemargin-\marginparsep\relax
      }%
    \else
      \setlength{\customcommentwidth}{%
        \dimexpr \paperwidth-1in-\oddsidemargin-\textwidth-\marginparsep\relax
      }%
    \fi
  \else
    \setlength{\customcommentwidth}{\marginparwidth}%
  \fi

  \ifdim\customcommentwidth<0.1in
    \setlength{\customcommentwidth}{0.1in}%
  \fi

  \setlength{\marginparwidth}{\customcommentwidth}%
  \marginpar{%
    \hsize=\customcommentwidth
    \linewidth=\customcommentwidth
    \parindent=0pt
    \raggedright
    \scriptsize
    \color{#1}%
    \hyphenpenalty=0
    \exhyphenpenalty=0
    \emergencystretch=1em
    #2\par
  }%
  \endgroup
}
\makeatother

\newcommand{\myparagraph}[1]{\smallskip\noindent\textbf{#1}}

\title{Solving Undiscounted Robust MDPs with General Uncertainty Sets}
\author {
    Linus Heck\textsuperscript{\rm 1},
    Kittiphon Phalakarn\textsuperscript{\rm 2},
    Yun Chen Tsai\textsuperscript{\rm 2,\rm 3},
    S.\ Akshay\textsuperscript{\rm 4},
    Sebastian Junges\textsuperscript{\rm 1}
}
\affiliations {
    \textsuperscript{\rm 1}Radboud University, Nijmegen, The Netherlands\\
    \textsuperscript{\rm 2}National Institute of Informatics, Tokyo, Japan\\
    \textsuperscript{\rm 3}SOKENDAI (The Graduate University for Advanced Studies), Kanagawa, Japan\\
    \textsuperscript{\rm 4}Indian Institute of Technology Bombay, Mumbai, India\\
    \{linus.heck, sebastian.junges\}@ru.nl,
    \{kphalakarn,yctsai\}@nii.ac.jp,
    akshayss@cse.iitb.ac.in
}

\nocopyright
\begin{document}

\maketitle

\begin{abstract}
Robust Markov decision processes (MDPs) model decision-making when the transition probabilities are known only to lie in uncertainty sets, such as KL-divergence or \(L_p\)-norm balls constructed from data.  
We study the undiscounted, indefinite-horizon setting, where the agent maximizes the worst-case expected total reward. 
Existing methods for this setting require uncertainty sets to be either polytopic or constant-support, excluding many uncertainty sets arising naturally from data. 
We give the first algorithm for 
uncertainty sets that need be neither polytopic nor constant-support. 
Our algorithm combines value iteration from below with a novel Bellman-like operator that provides a sound upper bound and hence a precision-based stopping criterion. 
In doing so, it addresses the difficulties posed by zero-reward states without requiring additional types of queries or structural modifications to the model. We conduct an experimental evaluation on MDPs from 24 standard benchmark families with up to millions of states.
The experiments demonstrate that the new algorithm is competitive with prior baselines on constant-support models and that the novel algorithm efficiently handles arbitrary-support uncertainty sets with only limited additional overhead.
\end{abstract}

\section{Introduction}
Robust Markov decision processes (MDPs) \cite{DBLP:journals/mor/Iyengar05,DBLP:journals/ior/NilimG05,DBLP:journals/mor/WiesemannKR13} describe how to act when the transition dynamics are not known exactly.
They arise, for example, when transitions are estimated from data or when an abstraction only approximates the underlying environment.
Rather than assuming exact transition probabilities, robust MDPs use \emph{uncertainty sets} of plausible transition distributions, such as KL-divergence or \(L_p\)-norm balls around the empirical transition distribution, and seek policies that perform well against the worst-case resolution of the uncertainty.
A robust MDP is naturally cast as a two-player game between the agent and nature: the agent chooses actions to maximize the expected total reward, and nature responds with a transition distribution from the uncertainty set to minimize it.
We assume \((s,\alpha)\)-rectangularity, the standard assumption under which uncertainty is local to each state-action pair and Bellman-style methods apply.

For discounted rewards, robust MDPs with KL-divergence balls, maximum-likelihood regions, and \(L_p\)-norm balls are well studied and efficiently solvable~\cite{DBLP:journals/mor/WiesemannKR13,DBLP:conf/nips/HoPW22,DBLP:journals/siamjo/RamaniG22,DBLP:conf/uai/ClavierPG24}.
We consider instead the \emph{indefinite-horizon, undiscounted} setting, natural for goal-reaching and safety-critical tasks \cite{DBLP:conf/aaai/BadingsA00PS22,DBLP:conf/aaai/BellyFG00V25}, where existing methods apply only under restrictive assumptions on the support of the transition distributions.
We give, to our knowledge, the first algorithm that solves such robust MDPs with general uncertainty sets.
Somewhat surprisingly, the algorithm admits a natural implementation; the difficulty lies in its proof of correctness.

The main technical obstacle arises from regions of zero-reward states. A region of zero-reward states is worth anything to the agent only if it can escape and collect reward later, and nature will try to prevent this.
Existing methods handle this in one of two ways.
First, when the sets are \emph{polytopic}, they have only finitely many extreme points, which existing methods exploit (see \cref{sec:related}).
Second, when they have \emph{constant support}~\cite{DBLP:conf/aaai/MeggendorferWW25}, all distributions share a support and every transition is bounded below by a known \(p_{\min}>0\), which keeps nature from driving an escape probability to zero, so the agent eventually escapes.
The sets we target admit neither device: KL-divergence balls, maximum-likelihood regions, and \(L_p\)-norm balls with \(1<p<\infty\) are curved rather than polytopic, with infinitely many extreme points, and they place probabilities arbitrarily close to zero with support varying across the set.
Non-polytopic and non-constant-support sets were already proposed for robust MDPs built from data by \citet{DBLP:journals/ior/NilimG05} and \citet{DBLP:journals/mor/Iyengar05}; the former also observe that polytopic models can poorly represent statistical uncertainty.
This compounds a difficulty inherent to the undiscounted setting: the Bellman operator is not a contraction, regardless of the uncertainty sets.
Value iteration from below converges to the value but gives no stopping criterion. To terminate with a precision guarantee, we need a sound upper bound.

To obtain such a sound upper bound, we introduce a Bellman-like operator that augments the robust Bellman update with a dedicated treatment of the zero-reward states.
It builds on ideas from \emph{finite} stochastic games~\cite{DBLP:conf/cav/PhalakarnTHH20,DBLP:conf/atva/PhalakarnTH25}, but a direct lift of that approach to robust MDPs would require enumerating the uncertainty set at each state and action, which is infeasible for the continuous sets we target.
To overcome this, our operator resolves these cycles on the fly, as part of the value iteration itself: rewarding states receive the standard robust update, while the zero-reward states are resolved in an order that breaks the cycles nature would exploit, assigning each the value it can actually enforce by escaping.
Crucially, the operator accesses each uncertainty set only through the worst-case expectation \(\inf_{\delta\in\mathcal{P}(s,\alpha)}\E_{s'\sim\delta}[x(s')]\) of a value vector \(x\), exactly as the standard robust operator does, so no enumeration is needed.
Moreover, it needs no structural analysis or modification of the MDP, such as the end-component elimination used by graph-based methods (\cref{sec:related}).

\myparagraph{Contributions.} In summary, our contributions are: %
\begin{compactenum}    
\item We introduce a Bellman-like operator for indefinite-horizon, \((s,\alpha)\)-rectangular robust MDPs that computes a sound upper bound on the value without assuming constant support, supporting KL-divergence balls, maximum-likelihood regions, and \(L_p\)-norm balls (\(1 < p < \infty\)) with arbitrary support (\cref{sec:operator}).
\item We show that the operator requires essentially the same oracle access as standard robust value iteration, needing no structural analysis or modification of the model, such as end-component elimination (\cref{sec:impl}).
\item Embedding this operator into optimistic value iteration, we obtain the first algorithm to solve such robust MDPs, returning arbitrarily close bounds (\cref{sec:ervi}).
\item We implement this algorithm and perform an extensive set of experiments on MDPs from 24 families. The results show that our approach outperforms the state of the art on RMDPs supported by both tools, and solves non-constant-support RMDPs beyond the reach of prior work (\cref{sec:exp}).
\end{compactenum}

\smallskip\noindent All proofs are included in the appendix.

\section{Problem Statement}\label{sec:problem}

\begin{table}[tbp]
    \centering
    \footnotesize
    \setlength{\tabcolsep}{0.3pt}
    \renewcommand{\arraystretch}{0.95}
    \begin{tabular}{cccc}
        \toprule
        \shortstack{Uncertainty\\set}
        & \shortstack{Distance/divergence \\ \(d(\delta,\bar{\delta}_{s,\alpha})\)}
        & \shortstack{Constant-\\support}
        & Polytopic \\
        \midrule
        \(L_p\)-norm
        & \(\lVert \delta-\bar{\delta}_{s,\alpha}\rVert_p\)
        & no
        & iff \(p {\in} \{1,\infty\}\)\\
        Forward KL
        & \({\sum_{s'\in S_{s,\alpha}}}\delta(s')\log
  \frac{\delta(s')}{\bar{\delta}_{s,\alpha}(s')}\)
          & no
        & no \\
        Reverse KL
        & \({\sum_{s'\in S_{s,\alpha}}}\bar{\delta}_{s,\alpha}(s')\log
  \frac{\bar{\delta}_{s,\alpha}(s')}{\delta(s')}\)
        & yes
        & no \\
        Pearson \(\chi^2\)
        & \({\sum_{s'\in S_{s,\alpha}}}
      \frac{(\delta(s')-\bar{\delta}_{s,\alpha}(s'))^2}
           {\bar{\delta}_{s,\alpha}(s')}\)
        & no
        & no \\
        Wasserstein
        & \({\min_{\gamma\in\Gamma(\delta,\bar{\delta}_{s,\alpha})}}
\langle c,\gamma\rangle\)
        & no
        & yes \\
        Interval
        & \textit{not distance-based}
        & no
        & yes \\
        \bottomrule
    \end{tabular}
    \caption{Summary of uncertainty sets for robust MDPs}
    \label{table:distancefunc}
\end{table}

Let $S$ be a finite set. The set of all functions from $S$ to $\R_{\ge0}$ is $\R^S_{\ge0}$. For $x,y \in \R^S_{\ge0}$, we write $x \le y$ iff $x(s) \le y(s)$ for all $s \in S$. The set of all discrete probability distributions on $S$ is $\Distr(S) \coloneq \{\delta : S \to [0,1] \mid \sum_{s \in S} \delta(s) = 1\}$. The support of a distribution $\delta \in \Distr(S)$ is $\supp(\delta) \coloneq \{ s \in S \mid \delta(s) \neq 0\}$. The \emph{function-distribution expectation} of a function $x \in \R^S_{\ge0}$ for a distribution $\delta \in \Distr(S)$ is $\E_{s \sim \delta}[x(s)] \coloneq \sum_{s \in S} \delta(s) \cdot x(s)$. 
We use \([\,\cdot\,]\) as the Iverson bracket: \([\,p\,]\) is 1 if the predicate $p$ is true and $0$ otherwise. 

We define ($(s,\alpha)$-rectangular) robust MDPs as follows:
\begin{definition}[Robust MDP]
    \label{def:robustmdp}
    A \emph{robust MDP} is a tuple $\mathcal{M} = (S, \Act, s_I, \mathcal{P}, r)$ where $S$ is a finite set of \emph{states}, $\Act$ is a finite set of \emph{actions}, $s_I \in S$ is the \emph{initial} state, $\mathcal{P}\colon S \times \Act \rightarrow 2^{\Distr(S)} \setminus \{\emptyset\}$ is the \emph{uncertain transition function}, and $r\colon S \to \R_{\geq 0}$ is a non-negative \emph{state reward function}.
\end{definition}

\begin{figure}
\centering
\begin{tikzpicture}
    \node [state,label={[align=center]below:{$r=0$\\$(x = 4)$}}] at (0,0) (s0) {$s_0$};
    \node [state,label={[align=center]below:{$r=1$\\$(x = 2)$}}] at (2,0) (s1) {$s_1$};
    \node [state,label={[align=center]below:{$r=0$\\$(x = 1)$}}] at (4,0) (s2) {$s_2$};

    \path[->] (s0) edge[loop left] node{$\alpha_0$} (s0);
    \path[->] (s0) edge node[pos=0.25,below]{$\alpha_1$} node[pos=0.75,above]{$p$} (s1);
    \path[->] (1,0) edge[bend right=50] node[above]{$1-p$} (s0);
    \path[->] (s1) edge (s2);
    \path[->] (s2) edge[loop right] (s2);
\end{tikzpicture}
\caption{An example of a robust MDP ($p \in [0.5,1]$).}
\label{fig:rmdp}
\end{figure}
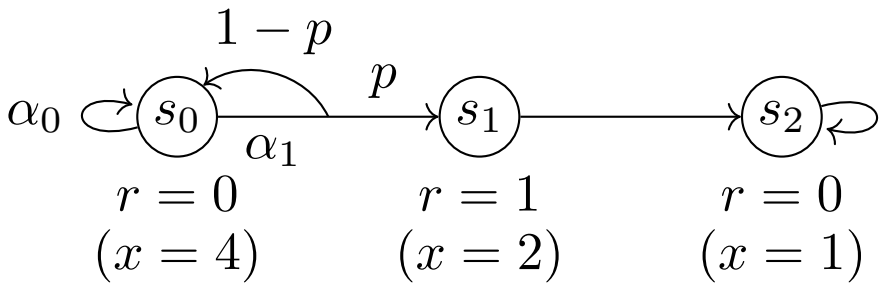
\begin{example}
\label{ex:runningex}
\cref{fig:rmdp} provides an example of a robust MDP, where $p \in [0.5,1]$. For the action $\alpha_1$ at $s_0$, let $\delta_p \in \mathcal{P}(s_0,\alpha_1)$ denote a probability distribution with $\delta_p(s_0) = 1-p$ and $\delta_p(s_1) = p$. The robust MDP does not have constant support: 
$\supp(\delta_p) = \{s_0,s_1\}$ for $p \in [0.5,1)$ and $\supp(\delta_1) = \{s_1\}$.%
\end{example}

We call $\mathcal{P}(s,\alpha)$ the \emph{uncertainty set} at $(s,\alpha)$. We assume all uncertainty sets are \emph{compact}. We mainly consider \emph{distance-based} uncertainty sets: given a distance function $d\colon \Delta(S)\times\Delta(S)\to\mathbb{R}_{\geq 0}$, a radius $\varrho\in\mathbb{R}_{\geq 0}$, and a \emph{nominal distribution} $\bar{\delta}_{s,\alpha}\in \Delta(S)$ for each $(s,\alpha) \in S \times \Act$, we define $\mathcal{P}(s,\alpha) \coloneq \{\delta\in\Delta(S)\mid d(\delta,\bar{\delta}_{s,\alpha})\leq \varrho\}$. Common uncertainty sets for robust MDPs are summarized in~\cref{table:distancefunc}. See~\cite{DBLP:journals/siamjo/RamaniG22} for more details.

A \emph{policy for the player} is a map \(\stratp \colon S \rightarrow \Act\), while a \emph{policy for nature} is a map \(\stratn \colon S \times \Act \rightarrow \Distr(S)\) such that $\stratn(s,\alpha) \in \mathcal{P}(s,\alpha)$ for all $(s,\alpha) \in S \times \Act$. We restrict to policies of this type (i.e., memoryless deterministic ones) as they are sufficient for the objective we consider; we show this explicitly in \cref{app:attainment}.

An \emph{infinite path} through a robust MDP is a sequence \(\rho = s_0 \alpha_0 \delta_0 s_1 \alpha_1 \delta_1 \ldots \in (S \times \Act \times \Distr(S))^\omega\) such that, for all $i \in \mathbb{N}$, $\delta_i \in \mathcal{P}(s_i,\alpha_i)$ and $s_{i+1} \in \supp(\delta_i)$. %
A pair of policies $(\stratp, \stratn)$ and a state $s \in S$ induce a probability measure $\Pr_s^{\stratp, \stratn}$ over infinite paths starting at $s$ \cite{DBLP:books/daglib/0020348}. We define the \emph{total reward} of $\rho$ as
    \(
        \mathrm{TR}(\rho) \coloneq \textstyle\sum_{t=0}^\infty r(s_t).
    \)
The \emph{expected total reward} is defined below:
\begin{definition}[Expected Total Reward]
\label{def:value}
    The \emph{expected total reward} (or the \emph{value}) at a state $s \in S$ is
    \[
        V(s) \coloneq \sup_{\stratp} \inf_{\stratn} \E_{\rho \sim\Pr_s^{\stratp, \stratn}}[\mathrm{TR}(\rho)].
    \]
\end{definition}
\begin{mdframed}
\textbf{Problem statement.}
Given a robust MDP $\mathcal{M}$ and a tolerance $\varepsilon > 0$,
find bounds $L, U \in \R^S_{\ge0}$ such that:
$$L \leq V \leq U\quad\text{and}\quad U(s_I) - L(s_I) \leq \varepsilon.$$
\end{mdframed}
\noindent We assume that \(V(s) \neq \infty\) for all $s \in S$. Infinite values often indicate a modelling error, where resources can be accumulated indefinitely. Our assumption can be validated using the same approach as in the constant-support setting~\cite{DBLP:journals/fmsd/ChenFKPS13,DBLP:conf/aaai/MeggendorferWW25}, with the successor queries answered by \cref{thm:querygeneral}.%

A standard approach to compute these bounds is via \emph{value iteration} \cite{DBLP:conf/spin/ChatterjeeH08} using a suitable (robust) \emph{Bellman operator} \cite{DBLP:journals/ior/NilimG05}:
\begin{definition}[Robust Bellman Operator]
    \label{def:bellman}
    The \emph{robust Bellman operator} $\mathcal{B}\colon \R^S_{\ge0} \rightarrow \R^S_{\ge0}$ is defined as
    \[
        \mathcal{B}(x)(s) \coloneq r(s) + \max_{\alpha \in \Act}\,\inf_{\delta \in \mathcal{P}(s,\alpha)} \E_{s' \sim \delta}[x(s')].
    \]
\end{definition}
However, in the undiscounted setting $\mathcal{B}$ is not a contraction, so
Banach's fixed-point theorem does not apply and $\mathcal{B}$ may have several fixed points. While iterating from below yields a lower bound that converges to (the least fixed point) $V$, we cannot easily obtain upper bounds.  The standard remedy is to replace $\mathcal{B}$ by a \emph{sound} operator $\mathcal{A}$: a monotone operator whose \emph{unique} fixed point is $V$. Given such an $\mathcal{A}$, we can establish upper bounds and solve the problem statement by straightforward adaptations of sound variations of value iteration. 
Thus, in this paper, we construct such a sound robust Bellman operator $\A$, which we then embed in a value iteration that uses this operator adequately. 

\begin{example}\label{ex:runningex:B}
We continue with \cref{ex:runningex}. 
Consider the value vector $x$ shown in \cref{fig:rmdp}. We have that $x$ is a fixed point of $\B$, i.e., $\B(x) = x$. However, the value vector $V$ is $V(s_0) = V(s_1) = 1$ and $V(s_2) = 0$.
\end{example}

\section{Our Sound Robust Bellman Operator}
\label{sec:operator}

This section defines our sound robust Bellman operator \(\A\), which supports arbitrary compact uncertainty sets such as KL-divergence and $L_p$-norm balls. %

\subsection{Definition of the Operator}
A Bellman operator acts on an input $x \in \R^S_{\ge0}$ that we fix throughout this section.
We define, for each $s \in S$ and $\alpha \in \Act$, the value \(q_x(s,\alpha)\coloneq \inf_{\delta\in  \mathcal{P}(s,\alpha)}\E_{s'\sim\delta}[x(s')]\) as the continuation value the agent can achieve by taking action $\alpha$ under nature's worst-case response, and \(Z\coloneq \{s \in S \mid r(s)=0\}\) for the set of zero-reward states.

On states with positive rewards, $\A(x)$ coincides with $\B(x)$ (\cref{def:bellman}). 
Our \(\A\) repairs \(\B\) at zero-reward states by asking, for each such state, what value the agent can actually \emph{enforce}. 
A zero-reward state yields no immediate reward, so any value it has must come from eventually reaching a rewarding state outside $Z$. 
But nature may be able to keep the agent cycling among the zero-reward states and collecting nothing.
If nature can do so whenever the agent aims for a given value, that value is illusory: 
the agent trying to achieve this value never escapes $Z$ and obtains reward \(0\). 
We formalize this by fixing a target level \(\lambda > 0\) and identifying the states from which nature can trap the agent whenever it aims to enforce \(\lambda\).

\begin{definition}[$\lambda$-escape]
\label{def:escape}
Fix $x \in \R^S_{\ge0}$ and $\lambda > 0$.
A state $s \in Z$ \emph{$\lambda$-escapes (for $x$)} a set $T \subseteq Z$ if $\alpha \in \Act$ exists with  \[ q_x(s,\alpha) \ge \lambda\ \ \text{ and }\ \ \supp(\delta) \not\subseteq T\text{ for every }\delta \in \mathcal{P}(s,\alpha).\]
\end{definition}
Thus, a state is a $\lambda$-escape if the agent has an action guaranteeing at least $\lambda$ (for $x$) and that will leave $T$, no matter the nature response.
As \(\mathcal{P}(s,\alpha)\) is compact, an escape leaves \(T\) with probability \(\inf_{\delta \in \mathcal{P}(s,\alpha)} \sum_{s' \notin T} \delta(s') > 0\), which nature cannot drive to zero. This replaces the uniform lower bound \(p_{\min} > 0\) on transition probabilities assumed in prior work~\cite{DBLP:conf/aaai/MeggendorferWW25}.
Conversely, sets of states can be \emph{traps}:
\begin{definition}[$\lambda$-trap]
\label{def:trap}
Fix $x \in \R^S_{\ge0}$ and $\lambda > 0$.
A set $T \subseteq Z$ is a \emph{$\lambda$-trap (for $x$)} if for all $s \in T$, it is not the case that $s$ $\lambda$-escapes $T$.
We define the union of all $\lambda$-traps as $\T_x^\lambda$.
\end{definition}
\begin{lemma}
\label{lem:largesttrap}
    The set \(\mathcal{T}_x^\lambda\) is the largest $\lambda$-trap for $x$.
\end{lemma}
We say $s$ is \emph{trapped at level $\lambda$ (for $x$)} if $s \in \T_x^\lambda$, i.e., $s$ lies in the largest $\lambda$-trap.
If $s$ is trapped at level $\lambda$, achieving the value $\lambda$ is indeed illusory and the agent cannot enforce $\lambda$ by exiting from $\T_x^\lambda \subseteq Z$.

\begin{example}
\label{ex:runningex:traps}
Following \cref{ex:runningex:B}, 
we have $q_x(s_0,\alpha_1) = 2$. For $\lambda = 1.5$, $s_0$ $\lambda$-escapes $\{s_0\}$ via $\alpha_1$, and $\T_x^\lambda = \{s_2\}$. For $\lambda' = 3.5$, $\{s_0\}$ and $\{s_2\}$ are $\lambda'$-traps. We get $\T_x^{\lambda'} = \{s_0,s_2\}$.
\end{example}

We now define our sound robust Bellman operator $\A$. A pseudocode to compute $\A(x)$ is presented in \cref{sec:impl}.
\begin{definition}\label{def:ourbellman}
Our \emph{sound robust Bellman operator} $\A$ is defined, for $x \in \R^S_{\ge0}$, as
\[
    \A(x)(s) \coloneq \begin{cases}
        \max\left(\{\lambda>0\mid s\notin\T_x^\lambda\} \cup \{0\}\right) &\text{if } s \in Z, \\
        \B(x)(s) &\text{otherwise.}
    \end{cases}
\]
\end{definition}

Although \Cref{def:ourbellman} quantifies over all $\lambda > 0$, only
finitely many values matter: $\T_x^\lambda$
depends on $\lambda$ only through the set of actions with $q_x(s,\alpha) \ge
\lambda$. As the MDP is finite, $q_x$ takes only finitely many values, collected in
$Q_x \coloneq \{\, q_x(s,\alpha) \mid s \in Z,\ \alpha \in \Act \,\}$. Therefore, 
$\T_x^\lambda$ changes only as $\lambda$ crosses a value in $Q_x$. Consequently: 
\begin{lemma}\label{lem:finite-thresholds}
  For every zero-reward state $s \in Z$,
  \[
    \A(x)(s) = \max\bigl(\{\lambda \in Q_x \mid s \notin \T_x^\lambda\}
    \cup \{0\}\bigr).
  \]
\end{lemma}
\noindent This lemma also clarifies that the maximum in \cref{def:ourbellman} exists.
\begin{example}
We give $\A(x)$ for \cref{ex:runningex:traps}.
Since $r(s_1) \neq 0$, $\A(x)(s_1) = \B(x)(s_1) = 2$. For $s_0$, the largest $\lambda$ with $s \not\in \T_x^\lambda$ is $\lambda = q_x(s_0,\alpha_1)=2$, thus $\A(x)(s_0) = 2$. For $s_2$, note that $s_2 \in \T_x^\lambda$ for any $\lambda > 0$, thus $\A(x)(s_2) = 0$.
\end{example}

\subsection{Correctness}
\label{sec:correctness}
We now establish soundness, i.e., we prove the following:
\begin{theorem}[Soundness]\label{thm:sound}
For \(\A\) as in \cref{def:ourbellman} and \(V\) as in \cref{def:value},
\(\A\) is monotone and has \(V\) as its unique fixed point.
\end{theorem}
The remainder of this section develops the proof: We show that $\A$ is monotone (\cref{lem:mono}), that $V$ is the least fixed point of $\A$ (\cref{lem:lfp}), and that it is indeed the only fixed point of $\A$ (\cref{lem:unique}). Intuitively, everything rests on two facts: 
\(\B\) behaves well on the rewarding states, and \(\A\) excludes illusory values on the zero-reward states in~\(Z\).

We first state two helpful observations. The first is a simple reformulation of
\Cref{def:escape,def:trap}:
\begin{lemma}\label{def:closed}
Let \(x\in\R^S_{\ge0}\) and \(\lambda>0\). A set \(T\subseteq Z\) is a $\lambda$-trap for $x$ iff, for all \(s\in T\) and \(\alpha\in\Act\),
\[
q_x(s,\alpha)< \lambda \quad\text{ or }\quad \exists\delta\in \mathcal{P}(s,\alpha).\,\supp(\delta)\subseteq T.
\]
\end{lemma}
We immediately obtain monotonicity in $\lambda$:
\begin{lemma}\label{lem:trap-mono-lambda}
Let $x \in \R^S_{\ge0}$. If $0 < \lambda \le \lambda'$, then $\mathcal{T}_x^{\lambda} \subseteq \mathcal{T}_x^{\lambda'}$.
\end{lemma}
The following lemma characterizes $\lambda$-traps through the operator $\A$ itself:
A state is trapped at level \(\lambda\) exactly when the value assigned by \(\A\) is strictly smaller than \(\lambda\). 
\begin{lemma}\label{lem:closed}
Let \(x\in\R^S_{\ge0}\) and \(\lambda>0\). We have 
\[
    \T_x^\lambda = \{s\in Z\mid \A(x)(s)<\lambda\}.
\]
Further, for $x,y \in \R^S_{\ge0}$ with $x \leq y$, we have \(\T_y^\lambda\subseteq\T_x^\lambda\).
\end{lemma}
The second statement says that \(\lambda\)-traps shrink as \(x\) grows: larger continuation values \(q_x\) mean more actions guarantee at least \(\lambda\), so the agent has more ways to escape. Monotonicity then follows together with monotonicity of $\B$:
\begin{lemma}\label{lem:mono}
\(\A\) is monotone: \(x\le y\) implies \(\A(x)\le \A(y)\).
\end{lemma}

\begin{algorithm*}[t]
\caption{Evaluating our sound robust Bellman operator using oracles in \cref{sec:oracles}, returns $v = \A(x)$}
\label{algo_wp_v5}
\DontPrintSemicolon
\SetAlgoNoLine
\SetKwComment{tc}{$\triangleright$\ }{}
$\textsc{Apply}_\mathcal{A}(x)$\\ \Indp
$Z \gets \{s \in S \mid r(s) = 0\};$\quad\lForEach*{$s \in S$}{$v(s) \gets 0$}\tc*{initialize}
  \lForEach(\tc*[f]{continuation value, via (O1)}\label{alg:q}){$(s,\alpha)\in S\times\Act$}{$q_x(s,\alpha)\gets \texttt{calq}(x,s,\alpha)$}
  \lForEach(\tc*[f]{standard robust Bellman $\B(x)$}\label{alg:pos}){$s\in S\setminus Z$}{$v(s)\gets r(s)+\max_{\alpha\in\Act}q_x(s,\alpha)$}
  \ForEach(\tc*[f]{sweep over states in $Z$}){$\lambda\in Q_x \coloneq \{q_x(s,\alpha)\mid s\in Z,\ \alpha\in\Act\}$ \textnormal{in decreasing order}\label{alg:for_lambda}}{
     $T\gets\{s\in Z\mid v(s)<\lambda\}$\label{alg:T}
     \tc*{states not yet promoted}
   \While(\tc*[f]{Any escapes left? via (O2)}){\textnormal{exists} $s \in T$ \textnormal{s.t.} $\texttt{\textup{escape}}(s,\lambda,T,x)$\label{alg:while}}{
        $v(s)\gets\lambda$;\quad$T\gets T\setminus\{s\}$\label{alg:assign_v} \tc*{largest non-illusionary value}
     }
  }
  \Return $v$
\end{algorithm*}
We now relate $\A$ and $\B$: (1) correcting for traps can only lower the value, i.e., \(\A(x)\leq \B(x)\). (2) If $x$ is small enough, then there are no traps, i.e., if \(x\leq \A(x)\), then \(\A(x)=\B(x)\), and (3) $\A$ and $\B$ behave equivalently when iterating from below.
Using the equivalence of $\A$ and $\B$, we can then obtain that $V$ (\cref{def:value}) is the \emph{least} fixed point of $\A$:
\begin{lemma}\label{lem:lfp}
$V$ is the least fixed point of \(\A\).
\end{lemma}
To show that \(\A\) has a unique fixed point, we need to additionally show that there are no larger fixed points of \(\A\). This is the main technical hurdle towards proving \cref{thm:sound}. Intuitively, the argument is that such a fixed point \(x > V\) would rest on a \(\lambda\)-trap w.r.t.\ \(x\). However, as \(\A\) assigns each trapped state its largest non-illusory value, which is below \(\lambda\), it cannot be a fixed point, which leads to a contradiction.
\begin{theorem}\label{lem:unique}
For every \(x\in\R^S_{\ge0}\),
\(
x\leq\A(x)\Longrightarrow x\leq V.
\)
In particular, \(V\) is the unique fixed point of \(\A\).
\end{theorem}
For the proof, we use the \emph{maximality inheritance} argument as in \cite{DBLP:journals/iandc/EisentrautKKW22,DBLP:conf/atva/PhalakarnTH25}:
We assume that there is another (post)-fixed point $x \leq \A(x)$, which must be bigger than $V$ by \cref{lem:lfp}. Then, among states where $V$ and $x$ disagree maximally, there is a subset $T$ that is a $\lambda$-trap for $x$ (for some $\lambda$) and all of whose states $s \in T$ have $x(s) = \lambda$. As $T$ is a $\lambda$-trap, we have \(\A(x)(s)<\lambda\), while \(\lambda=x(s)\leq\A(x)(s)\), a contradiction.

\section{Operationalizing Our Bellman Operator}\label{sec:impl}
We discuss how to operationalize $\A$: 
We highlight the limited types of interaction with the uncertainty set and provide pseudocode that implements our operator and prove this pseudocode correct, before discussing optimizations and our actual implementation of the pseudocode.

\subsection{Required Uncertainty Oracles}
\label{sec:oracles}
Our operator $\A$ reasons about the continuation values $q_x(s,\alpha)$ and about the $\lambda$-escapes. Computing continuation values and the set of escapes depends on the uncertainty set. 
Towards an algorithm, we must implement two oracles: 
\begin{compactenum}
     \item[(O1)] \texttt{calq($x,s,\alpha$)}: give $\inf_{\delta \in \mathcal{P}(s,\alpha)} \E_{s' \sim \delta}[x(s')]$
    \item[(O2)] \texttt{escape($s,\lambda,T,x$)}: give true iff $s$ $\lambda$-escapes $T$ for $x$ %
\end{compactenum}

\smallskip\noindent In \cref{thm:query} below, we demonstrate that (O2) can be implemented by calling (O1) while remaining agnostic about the uncertainty set. Further, the oracle (O1) is already required by the standard robust Bellman operator $\B$ (\cref{def:bellman}). Implementations for these oracles are readily available in the literature \cite{DBLP:conf/nips/HoPW22}.
Consequently, for any compact uncertainty set for which a robust Bellman operator exists, we can implement our Bellman operator. 

\begin{theorem}
\label{thm:query}
Given $T \subseteq Z$ and $x \in \R^S_{\ge0}$. A state \(s \in T\) \(\lambda\)-escapes \(T\) (for $x$) 
iff there exists \(\alpha\in\Act\) such that
\[
  q_x(s,\alpha)\ge\lambda
  \quad\text{and}\quad
  \textstyle
  \inf_{\delta\in\mathcal{P} (s,\alpha)}\E_{s'\sim\delta}\big[[\,s'\notin T\,]\big]>0.
\]
\end{theorem}
As $q_x$ is computed via (O1) anyway, we need one additional call per available action to (O1) to implement (O2).

\subsection{Algorithm}
\Cref{algo_wp_v5} evaluates $\A(x)$ for any given $x \in \R^S_{\ge0}$: line~\ref{alg:q} first computes $q_x(s, \alpha)$ for every $(s,\alpha) \in S \times \Act$, just like the standard robust Bellman operator $\B$. 
Then, line~\ref{alg:pos} applies $\B$ on positive-reward states, and line~\ref{alg:for_lambda} sweeps over $Z$, i.e., it sweeps over the finitely many values $\lambda \in Q_x$ (see \cref{lem:finite-thresholds}). 

The sweep considers the candidate values in $Q_x$ in decreasing order. 
For a threshold \(\lambda \in Q_x\), the working set constructed in line~\ref{alg:T} is \(T=\{s\in Z\mid v(s)<\lambda\}\),
the zero-reward states whose tentative value $v(s)$ is below \(\lambda\).
Then, the while loop in line~\ref{alg:while} repeatedly promotes any state in $T$ that \(\lambda\)-escapes \(T\). Promotion in line~\ref{alg:assign_v} sets the state's value to \(\lambda\) and removes it from \(T\).
Promoting one state can enable others to escape (as $T$ shrinks), so the loop repeats until no state qualifies, and the sweep then moves to the next threshold. 
Thus, each zero-reward state is assigned the highest level it can enforce, resolved from the most valuable downward.

\myparagraph{Complexity.} We formulate the runtime complexity of \cref{algo_wp_v5} as the number of oracle query calls. Line~\ref{alg:q} requires $|S \times \Act|$ (O1) calls. For (O2), first note that the size of $Q_x$ is at most $|S \times \Act|$. The while loop in line~\ref{alg:while} can repeat up to $|S|$ times to find one $\lambda$-escape. Moreover, once a state is promoted, the remaining states may be able to escape and the algorithm may need to loop again. As up to $|S|$ states can be promoted, this results in up to $|S|^2$ (O2) calls for each $\lambda \in Q_x$. Thus, \cref{algo_wp_v5} makes at most $|S \times \Act| \cdot |S|^2$ (O2) calls.

\subsection{Correctness}
We establish equivalence of \cref{algo_wp_v5} with $\A$ from \cref{def:ourbellman}:
\begin{theorem}\label{lem:algcorrect}
$\textsc{\textup{Apply}}_\mathcal{A}(x) = \A(x)$ for all $x \in \R^S_{\ge0}$.
\end{theorem}
We now argue why \cref{lem:algcorrect} holds.
Fix an arbitrary \(x\in\R^S_{\ge0}\). 
First, observe that on positive reward states, the algorithm applies the \(\B\)-update, which already equals \(\A\).
The zero-reward states are assigned values in the sweep. The following invariant describes how they are assigned:
\begin{lemma}\label{lem:alg:invariant}
In \cref{algo_wp_v5}, each \(s\in Z\) is assigned in line~\ref{alg:assign_v} at most once. Thus, \(\textsc{\textup{Apply}}_\mathcal{A}(x)(s)\) is the threshold $\lambda$ at which \(s\) is assigned or \(0\). 
Moreover, for each \(\lambda\in Q_x\), once the iteration for \(\lambda\) completes, the states remaining in \(T\) are exactly those whose \emph{final} value is below \(\lambda\):
\(
  T = \{s\in Z\mid \textsc{\textup{Apply}}_\mathcal{A}(x)(s) < \lambda\}.
\)
\end{lemma}

Intuitively, the while loop in line~\ref{alg:while} removes \(\lambda\)-escapes from \(T\) until no \(\lambda\)-escape is left in \(T\), which, by definition, makes \(T\) a \(\lambda\)-trap. As we are iterating from above, the remaining \(T\) is the largest such set. This gives us:

\begin{lemma}\label{lem:alg:traps}
\(\T_x^\lambda=\{s\in Z \mid \textsc{\textup{Apply}}_\A(x)(s)<\lambda\}\) for \(\lambda {>} 0\).
\end{lemma}
\cref{lem:algcorrect} follows by combining \cref{lem:alg:traps} with \cref{lem:closed}: \(\{s\in Z\mid \textsc{Apply}_\mathcal{A}(x)(s)<\lambda\}=\{s\in Z\mid\A(x)(s)<\lambda\}\) for every \(\lambda>0\), therefore \(\textsc{Apply}_\A(x)=\A(x)\).

\subsection{Optimized Escape Oracle}
\label{sec:optoracles}
While \cref{thm:query} clarifies that oracle invocations (O2) can be implemented via an uncertainty-set agnostic reduction, the quadratic number of (O2) checks makes it a natural target for dedicated checks. As an illustration, we show such an optimized oracle for \(L_p\)-norm and additionally provide oracles for \(\chi^2\) and KL in \cref{app:oracles}.
Here, we consider \(L_p\)-norm with $1 \leq p < \infty$:
Answering (O1) involves sorting in the case of \(p=1\) and requires solving a convex optimization problem with \(|S_{s, \alpha}|\) variables for general \(p\). Using the following lemma, we can check (O2) in \(\mathcal{O}(|S_{s, \alpha}|)\) for any \(p\).%
\begin{lemma}
\label{thm:escape:lp}
    For \(L_p\)-norm uncertainty sets for \(1 \leq p < \infty\): \(
    \mathcal{P}(s, \alpha) \coloneq \{\delta \in \Distr(S) \mid \supp(\delta) \subseteq S_{s,\alpha} \text{ and } ||\delta-\mu||_p {\leq} \varrho\}
    \),
    where \(\mu \coloneq \bar{\delta}_{s,\alpha}\) is the nominal distribution, \(\varrho \in \R_{\geq 0}\) is the radius, and \(S_{s, \alpha} \subseteq S\) is the base support, we have that
     \(\exists \delta \in \mathcal{P}(s,\alpha).\, \supp(\delta) \subseteq T\)
     iff \(T \cap S_{s, \alpha} \neq \emptyset\) and
     \[
     \left(
     \sum_{s' \in S_{s,\alpha} \setminus T} \mu(s')^p +
     \frac{
        \left(\sum_{s' \in S_{s,\alpha} \setminus T} \mu(s')\right)^p
     }{
        |T \cap S_{s,\alpha}|^{p-1}
     }\right)^{1/p} \leq \varrho.
     \]
\end{lemma}

\subsection{Efficient Implementation}
\label{sec:code}

We implemented \cref{algo_wp_v5} in Julia \cite{Julia-2017}. The full code for the operator itself, used verbatim in the experiments, can be found in \cref{app:implementation} ($\sim$100 lines of code). We describe the  optimizations that make the operator scale.

\myparagraph{Keeping the set of pending state-action pairs.} 
Rather than testing the \(\lambda\)-escape condition (line~\ref{alg:while}) for every \(s \in T\), we maintain a working set of \emph{pending} state-action pairs that may newly satisfy it, and query (O2) only for those. 
When the sweep reaches threshold \(\lambda\), the pending set is seeded with the pairs \((s,\alpha)\) whose guaranteed value \(q_x(s,\alpha)\) equals \(\lambda\), pairs with a larger value became eligible at an earlier threshold.

\myparagraph{Maintaining \(\boldsymbol{T}\) incrementally.}
While \cref{algo_wp_v5} recomputes \(T\) at each threshold in line~\ref{alg:T}, our implementation iteratively prunes \(T\) instead. We initialize \(T\) to \(Z\). We furthermore ignore thresholds equal to zero as their promotion has no effect. 
By descending over the thresholds, a promoted state never re-enters \(T\). 
Consequently, the maintained set satisfies line~\ref{alg:T} as an invariant throughout the sweep (\cref{lem:alg:invariant}).

\myparagraph{Other optimizations.}
Our implementation performs minimal allocations per iteration as it reuses the same workspace memory at each iteration and precomputes static information, such as the zero-reward states, and possible predecessors for each state that are used to update the pending set.

\section{Escape Robust Value Iteration}
\label{sec:vi}
\label{sec:ervi}
We now use our $\A$ to solve the problem: computing \(L, U\) with \(L \le V \le U\) and \(U(s_I) - L(s_I) \le \varepsilon\).
Iterating either \(\A\) or \(\B\) from below converges to \(V\) (\cref{lem:lfp}), giving a lower bound \(L \le V\).
On its own, this gives neither an upper bound nor a stopping criterion.
We therefore embed \(\A\) into \emph{optimistic value iteration} (OVI)~\cite{DBLP:conf/cav/HartmannsK20}, which adds a stopping criterion by constructing and verifying a candidate upper bound.
We call the resulting algorithm \emph{Escape Robust Value Iteration} (ERVI), an instantiation of OVI using both $\A$ and $\B$.

\Cref{algo_ervi} presents ERVI, which interleaves value iteration with verification of an upper bound.
Its inner loop (line~\ref{alg2:while_l}) iterates \(\B\) from below until the gap \(\B(L) - L\) falls below \(\varepsilon'\); as $L$ starts from zero, it keeps \(L \le V\) throughout (\cref{lem:lfp}).
We iterate \(\B\) rather than \(\A\) here, as the two agree on the iterates from below (\cref{sec:correctness}) while \(\B\) avoids the trap computation.
Line~\ref{alg2:compute_u} then forms a candidate upper bound \(U \coloneq L + \varepsilon\).
If \(\A(U) \le U\), then \(V \le U\) by Park induction \cite{Park}.

\begin{algorithm}[t]
\caption{Our Escape Robust Value Iteration (ERVI)}
\label{algo_ervi}
\DontPrintSemicolon
\SetAlgoNoLine
\SetKwComment{tc}{$\triangleright$\ }{}
$\textsc{ERVI}(\M,\varepsilon)$\\ \Indp
    $\varepsilon' \gets \varepsilon$;\quad\lForEach{$s \in S$}{$L(s) \gets 0$}
    \While{\textbf{\upshape{true}}}{
        \While(\label{alg2:while_l}){\textnormal{exists} $s \in S$ \textnormal{s.t.} $\B(L)(s) - L(s) > \varepsilon'$}{$L \gets \B(L)$}
        \lForEach(\label{alg2:compute_u}){$s \in S$}{$U(s) \gets L(s) + \varepsilon$}
        \For(\label{alg2:for_epsilon}){$\lceil 1/\varepsilon'\rceil$ \textnormal{times}}{
            $U' \gets \A(U)$;\ \ \ \lIf(\label{alg2:terminate}){$U' \leq U$}{\Return $(L,U)$}
            \lForEach(\label{alg2:u_min}){$s \in S$}{$U(s) \gets \min(U(s),U'(s))$}
        }
        $\varepsilon' \gets \varepsilon'/2$
    }
\end{algorithm}

Line~\ref{alg2:for_epsilon} then verifies this upper-bound candidate.
At each iteration, line~\ref{alg2:terminate} checks whether \(\A(U) \le U\); if so, ERVI returns \((L, U)\), which satisfies \(L \le V \le U\) and \(U(s_I) - L(s_I) \le \varepsilon\).
Otherwise, line~\ref{alg2:u_min} tightens the candidate and rechecks.
When \(U \ge V\), this iteration stays above \(V\) and, as \(\A\) has a unique fixed point (\cref{lem:unique}), converges to \(V\), so the check eventually succeeds.
The candidate \(U \coloneq L + \varepsilon\) may, however, be too low (\(U \not\ge V\)), in which case the check never succeeds.
After \(\lceil 1/\varepsilon' \rceil\) iterations, ERVI then halves \(\varepsilon'\), refines \(L\) closer to \(V\), and forms a new candidate.
The following theorem shows that ERVI is a sound and complete approach for the problem statement.
\begin{theorem}\label{thm:ervi_correct}
Given a robust MDP \(\M\) and tolerance \(\varepsilon > 0\), \(\textsc{ERVI}(\M, \varepsilon)\) in \cref{algo_ervi} terminates and returns \(L, U \in \R^S\) with (1)~\(L \le V \le U\) and (2)~\(U(s_I) - L(s_I) \le \varepsilon\).
\end{theorem}

\noindent We emphasize that our completeness proof relies on the fact that $\A$ has a unique fixed point. Replacing $\A$ with $\B$ in line~\ref{alg2:terminate} results in a semialgorithm that may not terminate.

\section{Experimental Evaluation}\label{sec:exp}

\input{figures/scatterplots}

We investigate the performance and applicability of the proposed Escape Robust Value Iteration (ERVI), i.e., the variation of OVI (\cref{sec:vi}) that utilizes our new Robust Bellman operator $\A$ (\cref{sec:impl}). The implementation and all considered benchmarks are publicly available\footnote{Code, benchmarks: \url{https://doi.org/10.5281/zenodo.24751028}}.

\myparagraph{Research questions.} We ask the following questions:
\begin{compactenum}
    \item[Q1:] \emph{How does ERVI compare to (naïve, incomplete) OVI?}
    \item[Q2:] \emph{How does ERVI compare to the state of the art on constant-support \(L_1\) and \(L_2\) instances?}
    \item[Q3:] \emph{Can ERVI solve non-constant-support instances across the considered uncertainty set types and model sizes?}
\end{compactenum}

\myparagraph{Implementation.} 
We implemented ERVI in plain Julia \cite{Julia-2017} alongside oracles for \(L_p\)-norm, \(\chi^2\), and forward KL uncertainty sets.
We use topological VI for the lower-bound iterations.
While ERVI is sound and complete under its assumption of correct answers by oracles, for correct answers, the oracles may need to produce irrational, even non-algebraic numbers. We therefore resort to a floating-point implementation.
All considered tools, including our implementation, use 64-bit floating-point numbers.

\myparagraph{Baselines and Setup.}
As baselines, we compared against naive OVI---specifically, our implementation of ERVI but using  $\B$ for both value iteration and upper-bound verification---and the implementation of \citet{DBLP:conf/aaai/MeggendorferWW25} in the tool PET. PET accepts a different explicit format than our tool, which was translated one-to-one from our input, maintaining the same order of states and transitions.  All experiments ran once on a single core of an AMD Ryzen Threadripper PRO 5965WX with 12GB available memory. This was sufficient, as we observed no out of memory error in any experiment. The timeout was 30 minutes. All of the considered methods are deterministic and have insignificant variance in timing on fixed hardware. All tools ran with an absolute precision of \(10^{-6}\). 

\myparagraph{Benchmarks.}
We consider \emph{all} families of (non-robust) MDPs from~\cite{hartmanns2026revised}, a standard set in probabilistic model checking, with reachability or reward maximization specifications. For each, we pick a smaller and larger instance where possible.

We include all three benchmark families for $L_p$-norm uncertainty sets from \cite{DBLP:conf/aaai/MeggendorferWW25}. This yields 37 MDPs from 24  families, with between 116 and 3 million state-action-pairs. We use the standard conversion from reachability specifications into (sparse) reward specifications. As such, 84\% of the MDPs have only a single non-zero-reward state.
From each MDP, we create a separate robust MDP for each uncertainty set type in \(\{L_1, L_2, \chi^2, \text{KL}\}\) and each standard deviation \(\sigma \in \{0.1, 0.25, 0.5\}\). For each state-action pair, we sample a radius from the absolute normal distribution \(|\mathcal{N}(0, \sigma^2)|\). Of the 444 benchmarks, 84 are constant-support. This fixed benchmark suite and the scripts that generated it are available\footnotemark[\value{footnote}].

\myparagraph{Q1: Practical impact of \(\boldsymbol{\mathcal{A}}\).}
\emph{ERVI, using $\A$ and $\B$, solves substantially more instances within the time limit than naïve OVI, only using $\B$. On benchmarks solved by both, the approaches are competitive despite the overhead of $\A$ over $\B$.}
As discussed in \cref{sec:vi}, naïve OVI using \(\mathcal{B}\) instead of \(\mathcal{A}\) as an upper bound check is still sound but has no termination guarantee. 
We compare ERVI against OVI in \cref{fig:ervi-naive-walltime,fig:ervi-naive-iterations}.
On instances that both solve, the two approaches are competitive, despite the overhead that $\A$ has over $\B$.
ERVI solved 46 instances that OVI did not solve within the time limit, spanning 13 out of 24 benchmark families. Conversely, naïve OVI solved 7 instances that ERVI did not solve within the time limit. Among the 239 instances solved by both algorithms, ERVI was more than twice as fast on 68, whereas OVI was more than twice as fast on 43. 

For each solved instance, \cref{fig:bvi-time-a-vs-outside-a} plots the time spent inside the novel operator \(\textsc{Apply}_\mathcal{A}\) against the time spent anywhere else in the execution. In 242 of 285 solved instances, more time is spent outside the computation of \(\textsc{Apply}_\mathcal{A}\) than inside, and in 154 of 285 solved instances, 10x more time is spent outside \(\textsc{Apply}_\mathcal{A}\) than inside. Thus, the computation of \(\textsc{Apply}_\mathcal{A}\) does not dominate ERVI's runtime on most solved instances. This can be partially explained by ERVI calling \(\textsc{Apply}_\mathcal{A}\) far less often than \(\textsc{Apply}_\mathcal{B}\), as shown in \cref{fig:bvi-calls-ab}.

\myparagraph{Q2: Comparison on constant-support robust MDPs.}
\emph{ERVI outperforms PET on the constant-support benchmarks supported by both tools.}
Of the 84 constant-support instances, 45 are supported by PET~\cite{DBLP:conf/aaai/MeggendorferWW25}, namely those with \(L_1\) or \(L_2\) uncertainty sets. \Cref{fig:ervi-aaai25} shows all individual runtime comparisons between PET and ERVI. Among instances completed by both tools, ERVI was more than twice as fast on 18 instances, whereas PET was more than twice as fast on one. In addition, ERVI completed six instances on which PET timed out; the converse did not occur.%

\myparagraph{Q3: Applicability of ERVI.}
\emph{ERVI handles non-constant-support instances across all four uncertainty-set types and solves models with up to three million state-action pairs.}
ERVI solved 285 out of 444 instances, including 221 out of the 360 non-constant-support instances. \Cref{fig:bvi-walltime-size} plots ERVI's runtime against model size. Runtimes vary substantially even between similarly sized models, indicating that model size alone does not determine difficulty. 

\section{Related Work}\label{sec:related}

We refer to~\cite{DBLP:conf/birthday/SuilenBB0025} for a survey of robust MDPs, whose algorithmic treatment is predominantly discounted.

\myparagraph{Polytopic uncertainty and stochastic games.}
For polytopic uncertainty sets, the minimization over \(\mathcal{P}(s,\alpha)\) in \cref{def:bellman} is a linear program and attains its optimum at a vertex, so a polytopic robust MDP is a finite stochastic game in which nature chooses among the finitely many vertices~\cite{DBLP:journals/mor/Iyengar05}.
As their number is generally exponential, the vertices are selected implicitly rather than enumerated. Either way, for finite stochastic games, value iteration converges from below but gives no stopping criterion, and several sound variants exist: interval iteration~\cite{DBLP:journals/tcs/HaddadM18,DBLP:journals/theoretics/BrazdilCCFKKM0U25}, which deflates end components in every iteration to remove the spurious fixed points of \(\B\)~\cite{DBLP:journals/iandc/EisentrautKKW22,DBLP:conf/lics/KretinskyMW23}, and sound value iteration~\cite{DBLP:conf/cav/QuatmannK18,DBLP:journals/corr/abs-2509-14112}.
Technically closest to our operator, the widest-path operators~\cite{DBLP:conf/cav/PhalakarnTHH20,DBLP:conf/atva/PhalakarnTH25} instead provide a sound operator, whose unique fixed point is the value: they compute the value the agent can enforce by considering paths leaving a given set of states, and the maximality inheritance argument we use in \cref{lem:unique} originates there.
These constructions apply Dijkstra-like graph algorithms over the finitely many transition distributions, which is infeasible for the uncertainty sets we target, where a single state-action pair already has infinitely many extreme points.

\myparagraph{Beyond polytopic uncertainty.}
When uncertainty sets are convex, \citet{DBLP:conf/cav/PuggelliLSS13} shows that undiscounted verification of robust MDPs under constant-support is in \textbf{P}, via a convex programming argument.
Already for ordinary MDPs, however, such formulations do not scale as well as VI~\cite{hartmanns2026revised}.
Indeed, \citet{DBLP:conf/aaai/MeggendorferWW25} uses value iteration, but makes a constant-support assumption to avoid the need to compute traps on the fly. We compare against this approach in the experiments.

We instantiate our robust Bellman operator $\A$ within OVI~\cite{DBLP:conf/cav/HartmannsK20,DBLP:conf/atva/AzeemEKSW22}, but could also have used the variants above; however, OVI is a natural choice because no initial upper bound is needed.

\section{Conclusions}
In this paper, we introduced a new Bellman-like operator for indefinite-horizon, robust MDPs that computes a sound upper bound on the value, for general uncertainty sets. Surprisingly, though our proof of correctness is involved, the operator requires essentially the same oracle access as standard robust value iteration and can be easily embedded into standard optimistic value iteration. Our experiments show the effectiveness and wide applicability of our approach. 
As future work, it would be interesting to consider the more difficult case where the optimization directions are flipped.

\section*{Acknowledgments}
Kittiphon Phalakarn and Yun Chen Tsai are supported by the ASPIRE grant No. JPMJAP2301, JST. S. Akshay acknowledges partial support from the State Bank of India (SBI) Foundation Hub for Data Science \& Analytics at IIT Bombay and the Shridhar Shukla Chair Professorship in Digital Trust.%

\bibliography{aaai2027}

\clearpage
\setcounter{secnumdepth}{2}
\appendix
\crefalias{section}{appendix}
\section{Attainment of Optimal Policy}
\label{app:attainment}

For sufficiency of memoryless deterministic policies, we refer to \citet{DBLP:conf/aaai/MeggendorferWW25}. Here, we additionally show that a memoryless optimal policy can be attained in our setting. Note that \citet{DBLP:conf/aaai/MeggendorferWW25} show that this statement does not translate to the setting where the player minimizes the reward.
\begin{theorem}
    \label{thm:attainment}
    Let \(\M\) be a robust MDP with compact uncertainty sets as defined in \cref{def:robustmdp}. Player and nature have an optimal policy for the expected total reward.
\end{theorem}

\begin{proof}
    The challenge is to show this for nature; the statement for the player follows by finiteness of its action space.
    We first show that the map \(\varphi(\delta) \coloneq \E_{s \sim \delta}[V(s)]\) is continuous.
    For each \(n \in \mathbb{N}\), define  \(\varphi_n(\delta) \coloneq \E_{s \sim \delta}[\mathcal{B}^n(0)]\).
    Each \(\varphi_n\) is a finite linear combination of non-negative coefficients and thus continuous. We then have (by the expectation being a finite sum):
    \begin{align*}
        \varphi(\delta) &= \E_{s \sim \delta} \left[\lim_{n \rightarrow \infty} \mathcal{B}^n(0)(s)\right] \\
        &= \lim_{n \rightarrow \infty} \E_{s \sim \delta} [\mathcal{B}^n(0)(s)] 
        = \lim_{n \rightarrow \infty} \varphi_n(\delta).
    \end{align*}
    As \(\varphi\) is a non-decreasing pointwise limit of continuous functions, it is lower semicontinuous \cite[Lemma 2.41]{aliprantis2006infinite}. Since \(\mathcal{P}(s,\alpha)\) is compact, \(\varphi\) attains its infimum because it is lower semicontinuous \cite[Theorem 2.43]{aliprantis2006infinite}. That is, for each \((s,\alpha) \in S \times \Act\), there exists a \(\delta^*_{s,\alpha} \in \mathcal{P}(s,\alpha)\) such that \[
        \E_{s' \sim \delta^*}[V(s')] = \inf_{\delta} \E_{s' \sim \delta}[V(s')] = Q(s,\alpha).
    \]
    Let \(\stratn^*(s,\alpha)\coloneq\delta^*_{s,\alpha}\). We show that \(\stratn^*\) is optimal. Since
    \[
    V(s)\ge r(s)+\E_{\stratn^*(s,\alpha)}[V(s')],
    \]
    induction gives, for every \(\stratp\) and \(n\),
    \[
    \E_s^{\stratp,\stratn^*}\!\left[\sum_{t=0}^{n-1}r(s_t)\right]\le V(s).
    \]
    By monotone convergence,
    \(\E_s^{\stratp,\stratn^*}[\mathrm{TR}]\le V(s)\). Thus,
    \[
    V(s)\le\sup_{\stratp}\E_s^{\stratp,\stratn^*}[\mathrm{TR}]
    \le V(s),
    \]
    so \(\stratn^*\) is optimal.
\end{proof}

\section{Proofs for \Cref{sec:operator}}\label{app:proofs}
We denote $\mathbf{0} \in \R^S_{\ge0}$ as the zero function: $\mathbf{0}(s) = 0$ for all $s \in S$.

\subsection{Proof of \cref{lem:largesttrap}}
\begin{proof}
We first show that $\T_x^\lambda$ is a $\lambda$-trap for $x$. Let \(s \in \T_x^\lambda\) with an $\alpha \in \Act$ such that \(q_x(s,\alpha)\ge\lambda \). As \(s \in T\) for some $\lambda$-trap \(T\), we have that there exists \(\delta \in \mathcal{P}(s,\alpha)\) such that \(\supp(\delta) \subseteq T \subseteq \T_x^\lambda\). It is the largest by definition.
\end{proof}

\subsection{Proof of \cref{lem:finite-thresholds}}
\begin{proof}
Consider $\lambda \not\in Q_x$. If $\lambda > \max Q_x$, then all states are trapped and $s \not\in \T_x^\lambda$ does not hold. Otherwise, let $(s',\alpha')$ have the smallest $q_x(s',\alpha')$ with $q_x(s',\alpha') > \lambda$. Then, $q_x(s,\alpha) \geq \lambda$ iff $q_x(s,\alpha) \geq q_x(s',\alpha') > \lambda$. Therefore, $\T_x^\lambda = \T_x^{q_x(s',\alpha')}$. Note that, for each $\lambda < \max Q_x$, such $(s',\alpha')$ exists and $q_x(s',\alpha') \in Q_x$.
\end{proof}

\subsection{Proof of \cref{lem:trap-mono-lambda}}
\begin{proof}
We show that $\T_x^\lambda$ is a $\lambda'$-trap: by \cref{def:closed}, for all $s \in \T_x^\lambda$ and $\alpha \in \Act$, we have $q_x(s,\alpha) < \lambda \leq \lambda'$ or $\exists\delta\in\mathcal{P}(s,\alpha).\,\supp(\delta) \subseteq \T_x^\lambda$. Note that if the latter case holds, it holds independent of the value $\lambda$. Because $\T_x^{\lambda'}$ is the union of all $\lambda'$-traps (\cref{def:trap}), then $\T_x^\lambda \subseteq \T_x^{\lambda'}$.
\end{proof}

\subsection{Proof of \cref{lem:closed}}
\begin{proof}
For $s \in Z$, we prove that $s \in \T_x^\lambda$ iff $\A(x)(s) < \lambda$. Suppose $s \in \T_x^\lambda$, then \cref{lem:trap-mono-lambda} gives $s \in \T_x^{\lambda'}$ for any $\lambda' \geq \lambda$. Hence, $\A(x)(s) \coloneq \max(\{\hat{\lambda} > 0 \mid s \not\in \T_x^{\hat{\lambda}}\}\cup\{0\}) < \lambda$.

Suppose $\A(x)(s) < \lambda$, then $\A(x)(s) \coloneq \max(\{\hat{\lambda} > 0 \mid s \not\in \T_x^{\hat{\lambda}}\}\cup\{0\}) < \lambda$ and $s \in \T_x^\lambda$.

Now, let $x \le y$. Since \(q_x(s,\alpha)\le q_y(s,\alpha)\) for all \((s,\alpha) \in S \times \Act\), we obtain $q_y(s,\alpha) < \lambda$ implies $q_x(s,\alpha) < \lambda$, and any $\lambda$-trap for $y$ is a $\lambda$-trap for $x$. Thus, \cref{def:trap} gives 
\(\T_y^\lambda\subseteq\T_x^\lambda\).
\end{proof}

\subsection{Proof of \cref{lem:mono}}
\begin{proof}
First, for \(s\notin Z\), monotonicity of $\A$ follows from monotonicity of \(\B\). Let $x \le y$ and, towards a contradiction, suppose \(\A(x)(s)>\A(y)(s)\) for some \(s \in Z\). 
Pick $\lambda$ such that \(0 \leq \A(y)(s)<\lambda\leq \A(x)(s)\). 
Then, by \cref{lem:closed}, \(s\in\T_y^\lambda\subseteq\T_x^\lambda\) and \(\A(x)(s)<\lambda\), a contradiction.
\end{proof}

\subsection{Comparison of $\A$ and $\B$}
\label{app:lem:compare}
We formalize some textual claims in the main paper:
\begin{lemma}\label{cor:compare}
Let \(x \in \R^S_{\ge0}\). (1) \(\A(x)\leq \B(x)\). (2) If \(x\leq \A(x)\), then \(\A(x)=\B(x)\). (3) \(\A^n(\mathbf{0})=\B^n(\mathbf{0})\) for all \(n \in \mathbb{N}\).
\end{lemma}

\begin{proof}
(1) For $s \notin Z$, the operators agree by \cref{def:ourbellman}. 
Now assume towards a contradiction that $\A(x)(s) > \B(x)(s)$ for some $s \in Z$.
As $\A(x)(s) > \B(x)(s) \ge 0$, we may choose $\lambda > 0$ with $\B(x)(s) < \lambda \le \A(x)(s)$. 
Then, for every $\alpha \in \Act$, $q_x(s,\alpha) \leq \max_{\alpha \in \Act} q_x(s,\alpha) = \B(x)(s) < \lambda$ (note that $r(s) = 0$). By \cref{def:closed}, $\{s\}$ is a $\lambda$-trap for $x$. 
Hence, \cref{def:trap} provides $s \in \T_x^\lambda$. However, \cref{lem:closed} gives $\A(x)(s) < \lambda$, contradicting $\lambda \le \A(x)(s)$.

\medskip(2)~Assume $x \le \A(x)$. By (1), it remains to show $\B(x) \le \A(x)$.
Suppose not: there is $s \in S$ with $\A(x)(s) < \B(x)(s)$. 
Since $\A$ and $\B$ agree outside $Z$ (\cref{def:ourbellman}), $s \in Z$; 
moreover, pick $\lambda \coloneq \B(x)(s) > \A(x)(s) \ge 0$.
As $r(s) = 0$, we have $\B(x)(s) = \max_{\alpha \in \Act} q_x(s,\alpha)$, 
so we may pick $\alpha \in \Act$ with $q_x(s,\alpha) = \B(x)(s) = \lambda$. 
From $\A(x)(s) < \lambda$ and \cref{lem:closed},
$s \in \T_x^\lambda$.
Since $q_x(s,\alpha) \ge \lambda$, \cref{def:closed} yields $\delta \in \mathcal{P}(s,\alpha)$ with $\supp(\delta) \subseteq \T_x^\lambda$. 
For each $s' \in \supp(\delta)$, we have $s' \in \T_x^\lambda \subseteq Z$, 
so \cref{lem:closed} gives $\A(x)(s') < \lambda$.
With $x \le \A(x)$, we obtain $x(s') \le \A(x)(s') < \lambda$.
Since $x(s') < \lambda$ holds for all $s' \in \supp(\delta)$, we have
\(\E_{s'' \sim \delta}[x(s'')] < \lambda\). However, \[
\E_{s'' \sim \delta}[x(s'')] \geq \inf_{\delta' \in \mathcal{P}(s,\alpha)} \E_{s'' \sim \delta'}[x(s'')] = q_x(s,\alpha) = \lambda,
\]
a contradiction. Hence, \(\B(x)\leq \A(x)\) and \(\A(x) = \B(x)\).

\medskip(3)~We prove $\A^n(\mathbf{0}) = \B^n(\mathbf{0})$ for all $n \in \mathbb{N}$ by induction. The base case
$n = 0$ is immediate, since $\A^0(\mathbf{0}) = \mathbf{0} = \B^0(\mathbf{0})$. For the step, assume
$\A^n(\mathbf{0}) = \B^n(\mathbf{0})$ and let $v \coloneq \A^n(\mathbf{0})$. Since $\mathbf{0} \le \A(\mathbf{0})$ and $\A$ is
monotone (\cref{lem:mono}), applying $\A^n$ gives $\A^n(\mathbf{0}) \le \A^{n+1}(\mathbf{0})$,
that is, $v \le \A(v)$. By (2), we obtain $\A(v) = \B(v)$, so
\[
  \A^{n+1}(\mathbf{0}) = \A(v) = \B(v) = \B\bigl(\B^n(\mathbf{0})\bigr) = \B^{n+1}(\mathbf{0}). \qedhere
\]
\end{proof}

\subsection{Proof of \cref{lem:lfp}}
\begin{proof}
It is well-known that \(V=\sup_{n\in\mathbb N}\B^n(\mathbf0).\) By \cref{cor:compare}, \(V=\sup_{n\in\mathbb N}\A^n(\mathbf0).\) For every \(n\), \(\A^n(\mathbf0)\leq V\), so monotonicity gives \(\A^{n+1}(\mathbf0)\leq\A(V).\) Taking suprema gives \(V\leq\A(V)\). Hence, by \cref{cor:compare}, \(\A(V)=\B(V)=V.\) For any fixed point \(\mathbf{0} \le u=\A(u)\), we have \(\A^n(\mathbf{0})\le \A^n(u)=u\) for all \(n \in \mathbb{N}\). Taking suprema gives \(V\le u\).
Thus, \(V\) is the least fixed point of \(\A\).
\end{proof}

\subsection{Proof of \cref{lem:unique}}
\begin{proof}
Let \(x\leq\A(x)\) and suppose \(x\not\leq V\).
Then there is $s \in S$ with $V(s) < x(s)$.
We proceed with the \emph{maximality inheritance} argument similar to \cite{DBLP:journals/iandc/EisentrautKKW22,DBLP:conf/atva/PhalakarnTH25}. Define:
\begin{align*}
\gamma &\coloneq \max_{s \in S}\,(x(s)-V(s))>0, \\
M &\coloneq \{s \in S\mid x(s)-V(s)=\gamma\} \neq \emptyset, \\
\lambda &\coloneq \min_{s\in M}x(s),\\
T &\coloneq \{s\in M\mid x(s)=\lambda\} \neq \emptyset.
\end{align*}
In detail, $\gamma > 0$ is the maximum element-wise difference between $x$ and $V$, $M \neq \emptyset$ is the set of states with such difference, $\lambda$ is the smallest $x(s)$ among $s \in M$, and $\emptyset \neq T \subseteq M$ contains states with $x(s) = \lambda$.

\medskip\emph{Overview.} The proof consists of three parts. First, we argue that $T \subseteq Z$. Then, we show that $T$ is a $\lambda$-trap for $x$. Finally, we derive a contradiction: $T$ is a $\lambda$-trap for $x$ implies $x(s) \leq \A(x)(s) < \lambda$ for any $s \in T$, but $s \in T$ implies $x(s) = \lambda$.

\medskip\emph{(I) Proof that \(T \subseteq Z\)}.
Take any \(s\in T\). We need to prove \(r(s) = 0\).
Because $x \leq \A(x)$, \cref{cor:compare} gives \(x\leq \A(x)= \B(x)\). From $\B(x)(s) \coloneq r(s)+\max_{\alpha \in \Act} q_x(s,\alpha)$, we can choose \(\hat{\alpha} \in \Act\) with (1) \(\B(x)(s) = r(s)+q_x(s,\hat{\alpha}) \ge x(s)\).
Also note the following:
(2) Since \(V=\B(V)\), we have \(V(s) = \B(V)(s) \coloneq r(s) + \max_{\alpha \in \Act} q_V(s,\alpha) \ge r(s)+q_V(s,\hat{\alpha})\), and 
(3) Since \(x\leq V+\gamma\), we have \(q_x(s,\hat{\alpha})\le q_V(s,\hat{\alpha})+\gamma\).
Therefore, since $s \in T \subseteq M$,
\[
\gamma\overset{\text{def of \(M\)}}=x(s)-V(s) \overset{(1),(2)}\leq q_x(s,\hat{\alpha})-q_V(s,\hat{\alpha}) \overset{(3)}\leq \gamma.
\]
Thus, the inequalities (1)--(3) must be equalities: \(x(s)=r(s)+q_x(s,\hat{\alpha})\),
\(V(s)=r(s)+q_V(s,\hat{\alpha})\),
and \(q_x(s,\hat{\alpha})=q_V(s,\hat{\alpha})+\gamma\).
From $q_V(s,\hat{\alpha}) \coloneq \inf_{\delta \in \mathcal{P}(s,\hat{\alpha})} \E_{s'\sim\delta}[V(s')]$, pick \(\hat{\delta} \in \mathcal{P}(s,\hat{\alpha})\) such that \(\E_{s' \sim \hat{\delta}} [V(s')] = q_V(s,\hat{\alpha})\). This exists because of compactness of \(\mathcal{P}(s,\hat{\alpha})\). %
Then, \begin{align*}
    q_x(s,\hat{\alpha}) &\coloneq \inf_{\delta \in \mathcal{P}(s,\hat{\alpha})} \E_{s' \sim \delta}[x(s')]\\
    &\leq \E_{s' \sim \hat{\delta}} [x(s')]  &\text{(as \(q_x\) is the infimum)}\\
    &\overset{(\star)}{\leq} \E_{s' \sim \hat{\delta}} [V(s')] + \gamma &\text{(as \(x \leq V + \gamma\))} \\
    &= q_V(s,\hat{\alpha}) + \gamma &\text{(by choice of \(\hat{\delta}\))}\\
    &= q_x(s,\hat{\alpha}). &\text{(shown above)}
\end{align*}
Hence, \((\star)\) becomes an equality. We have
\[
    \mathbb E_{s'\sim\hat{\delta}}[x(s')-V(s')] = \gamma.
\]
Since \(x(s')-V(s')\le \gamma\) for all \(s'\in S\) (by the definition of $\gamma$), equality of the expectation is possible only if \(x(s')-V(s')=\gamma\) for every \(s' \in\supp(\hat{\delta})\). Thus, \(\supp(\hat{\delta})\subseteq M\).
We have
\begin{align*}
    \lambda &= x(s) &\text{(\(s \in T\))} \\
    &= r(s) + q_x(s,\hat{\alpha}) &\text{(shown above)}\\
    &= r(s) +  \E_{s' \sim \hat{\delta}} [x(s')] &\text{(shown above)} \\
    &\geq r(s) + \lambda. &\text{(def of \(\lambda\), \(\supp(\hat{\delta})\subseteq M\))}
\end{align*}
Thus, $r(s) \leq 0$, implying \(r(s)=0\) for any $s \in T$.

\medskip\emph{(II) Proof that \(T\) is a \(\lambda\)-trap for $x$.}
Let \(s \in T\). Following \cref{def:closed}, we need to show, for all \(\alpha \in \Act\), that \(q_x(s,\alpha) < \lambda\) or there exists \(\delta \in \mathcal{P}(s,\alpha)\) such that \(\supp(\delta) \subseteq T\). Assume the first case does not hold, i.e., \(q_x(s,\alpha) \ge \lambda\).
Since \(s \in T \subseteq Z\), we have that $r(s) = 0$ and \(q_V(s,\alpha) \leq \max_{\alpha \in \Act} q_V(s,\alpha) \coloneq \B(V)(s) = V(s) = \lambda - \gamma\). Thus,
\begin{align*}
    \lambda &\leq q_x(s,\alpha) &\text{(by assumption)} \\
    &\leq q_V(s,\alpha) + \gamma  &\text{(as $x \le V+\gamma$)} \\
    &\leq \lambda. &\text{(just shown)} 
\end{align*}
From $q_V(s,\alpha) := \inf_{\delta \in \mathcal{P}(s,\alpha)} \E_{s' \sim \delta} [V(s')]$, pick \(\hat{\delta} \in \mathcal{P}(s,\alpha)\) such that \(\E_{s' \sim \hat{\delta}} [V(s')] = q_V(s,\alpha)\). This again exists because of compactness of $\mathcal{P}(s,\alpha)$.
As above, this gives \(\supp(\hat{\delta}) \subseteq M\)
and \(\E_{s' \sim \hat{\delta}} [x(s')] = \lambda\).
Since \(\supp(\hat{\delta})\subseteq M\), every state in \(\supp(\hat{\delta})\) has
\(x\)-value at least \(\lambda\). Because \(\mathbb E_{s' \sim \hat{\delta}}[x(s')]=\lambda\), all states
in \(\supp(\hat{\delta})\) must have \(x\)-value exactly \(\lambda\). So,
\(\supp(\hat{\delta})\subseteq T\) when $q_x(s,\alpha) \ge \lambda$.
Thus, \(T\) is a \(\lambda\)-trap for $x$.

\medskip\emph{(III) Contradiction.}
Since \(T\) is a \(\lambda\)-trap for \(x\),
\(T\subseteq\T_x^\lambda\). Hence, by \cref{lem:closed},
for every \(s\in T\),
\(
\A(x)(s)<\lambda.
\)
But \(x\leq\A(x)\) and \(x(s)=\lambda\), so
\[
\lambda=x(s)\leq\A(x)(s)<\lambda,
\]
a contradiction. Thus \(x\leq V\).
Since \(V=\A(V)\), uniqueness follows.
\end{proof}

\section{Proofs for \cref{sec:impl}}\label{app:alg}

\subsection{Proof of \cref{thm:query}}
Rather than the specific theorem, we prove the following more general theorem.%
\begin{theorem}
    \label{thm:querygeneral}
    Given \(s \in S\), \(\alpha \in \Act\), and \(T \subseteq S\), we have \begin{align*}
    &\exists \delta \in \mathcal{P}(s,\alpha).\,\supp(\delta) \subseteq T\
    \text{iff}
    \inf_{\delta \in \mathcal{P}(s,\alpha)} \E_{s' \sim \delta}[[\,s'\notin T\,]] = 0.
    \end{align*}
\end{theorem}

\begin{proof}
    \enquote{\(\Rightarrow\)}:
    Let \(\delta \in \mathcal{P}(s,\alpha)\) be given such that \(\supp(\delta)\subseteq T\). Then, \(\E_{s' \sim \delta}[[\,s'\notin T\,]] = 0\) and the infimum is zero.
    \enquote{\(\Leftarrow\)}:
    Suppose the infimum is zero. Due to the compactness and continuity of \(\E_{s' \sim\,\cdot}[[\,s'\notin T\,]]\), there is \(\delta \in \mathcal{P}(s,\alpha)\) such that \(\E_{s' \sim \delta}[[\,s'\notin T\,]] = 0\). As \([s'\notin T] \in \{0,1\}\), we must have \([\,s'\notin T\,] = 0\) for all \(s' \in \supp(\delta)\). Thus, \(\supp(\delta) \subseteq T\).
\end{proof}

\noindent\cref{thm:query} follows immediately from \cref{def:escape} and \cref{thm:querygeneral}.

\subsection{Proof of \cref{lem:alg:invariant}}
\begin{proof}
Once \(v(s)\) is assigned, it is removed from \(T\); as the threshold $\lambda$ decreases and each round's \(T\) holds only states with \(v(s)<\lambda\), \(s\) is never reconsidered, so it is assigned at most once and its final value is the threshold $\lambda$ of that assignment (or \(0\)). 
At the end of the \(\lambda\)-round, \(v(s)\ge\lambda\) iff \(v(s)\) is assigned in a round with threshold at least \(\lambda\), i.e., iff \(\textsc{Apply}_\A(x)(s)\ge\lambda\). 
Thus, at the end of the \(\lambda\)-round, \(T=\{s\in Z\mid v(s)<\lambda\}=\{s\in Z\mid \textsc{Apply}_\A(x)(s)<\lambda\}\).
\end{proof}

\subsection{Proof of \cref{lem:alg:traps}}
\begin{proof}
We use $\A'$ as a shorthand for $\textsc{Apply}_\mathcal{A}$. Let \(T\coloneq\{s\in Z \mid \A'(x)(s)<\lambda\}\). 
We show both $T \subseteq \T_x^\lambda$ and $T \supseteq \T_x^\lambda$.

\medskip
\noindent $T \subseteq \T_x^\lambda$:
If $T = \emptyset$, then $T \subseteq \T_x^\lambda$ holds vacuously. So, we assume $T \neq \emptyset$.
By \cref{def:trap}, we must show that $T$ is a $\lambda$-trap for $x$.
Suppose not, then there is \(s'\in T\) that $\lambda$-escapes $T$. By \cref{def:escape}, there is $\alpha' \in \Act$ giving $q_x(s',\alpha') \geq \lambda$ and \(\supp(\delta)\not\subseteq T\) for every
\(\delta\in\mathcal{P}(s',\alpha')\).

Since \(\lambda\) need not be a threshold processed by the algorithm, 
let \(\lambda'\) be the smallest element of \(Q_x\) with \(\lambda'\ge\lambda\); 
it exists because \(q_x(s',\alpha')\ge\lambda\) is such a threshold, and \(\lambda'\le q_x(s',\alpha')\). 
By minimality of $\lambda'$, no threshold from $Q_x$ lies in \([\lambda,\lambda')\). 
Since every value \(\A'(x)(s)\) is from $Q_x$ or \(0\), none lies in \([\lambda,\lambda')\) either; hence $\A'(x)(s) < \lambda$ iff $\A'(x)(s) < \lambda'$, and \(T=\{s \in Z\mid\A'(x)(s)<\lambda'\}\). 

When the $\lambda'$-round terminates (cf. \cref{lem:alg:invariant}), the condition in line~\ref{alg:while} does not hold: no $s \in T$ $\lambda'$-escapes $T$. This implies $T$ is a $\lambda'$-trap. Yet, since $s' \in T$, $q_x(s',\alpha') \geq \lambda'$, and \(\supp(\delta)\not\subseteq T\) for every
\(\delta\in\mathcal{P}(s',\alpha')\), we have $s'$ $\lambda'$-escapes $T$. Hence, $T$ cannot be a $\lambda'$-trap, a contradiction. Therefore, $T \subseteq \T_x^\lambda$.

\medskip
\noindent $T \supseteq \T_x^\lambda$:
Suppose \(\T_x^\lambda\not\subseteq T\), then some state \(s \in \T_x^\lambda\) has \(\A'(x)(s)\ge\lambda\). Let $\lambda' \coloneq \max\{\A'(x)(s) \mid s \in \T_x^\lambda\} \geq \lambda$ with some $s' \in \T_x^\lambda$ giving $\A'(x)(s') = \lambda'$. %
Note that \cref{algo_wp_v5} considers the values in $Q_x$ in decreasing order. Because $\A'(x)(s) \leq \lambda'$ for all $s \in \T_x^\lambda$, $v(s)$ must be unassigned at the beginning of the $\lambda'$-round. Thus, we have $v(s) = 0 < \lambda'$ for all $s \in \T_x^\lambda$ at the beginning of the $\lambda'$-round. This gives $\T_x^\lambda \subseteq \{s \in Z \mid v(s) < \lambda'\}$. %

Since $\A'(x)(s') = \lambda'$, it satisfies the condition in line~\ref{alg:while}: $s'$ $\lambda'$-escapes $\{s \in Z \mid v(s) < \lambda'\}$. Since $\T_x^\lambda \subseteq \{s \in Z \mid v(s) < \lambda'\}$, $s'$ $\lambda'$-escapes $\T_x^\lambda$. From \cref{def:escape} and $\lambda' \geq \lambda$, $s'$ $\lambda'$-escapes $\T_x^\lambda$ implies $s'$ $\lambda$-escapes $\T_x^\lambda$. This contradicts \cref{lem:largesttrap} that \(\T_x^\lambda\) is a \(\lambda\)-trap. Hence, $\T_x^\lambda \subseteq T$.
\end{proof}
\section{Proof for \cref{sec:vi}}

\subsection{Proof of \cref{thm:ervi_correct}}

We first show nonexpansiveness of \(\A\).

\begin{lemma}\label{lem:nonexpansive}
The operator \(\A\) is nonexpansive:
\[
\lVert\A(x)-\A(y)\rVert_\infty
\leq \lVert x-y\rVert_\infty .
\]
\end{lemma}
\begin{proof}
Let \(d\coloneq\lVert x-y\rVert_\infty\). Then
\(
|q_x(s,\alpha)-q_y(s,\alpha)|\leq d
\)
for every \(s,\alpha\), which proves the claim for states outside \(Z\).
For \(s\in Z\), let \(\lambda>\A(x)(s)\). By
\cref{lem:closed}, \(s\in\T_x^\lambda\). Every
\(\lambda\)-trap for \(x\) is a \((\lambda+d)\)-trap for \(y\), as \(q_y(s,\alpha)\geq\lambda+d\) implies
\(q_x(s,\alpha)\geq\lambda\). Thus
\(s\in\T_y^{\lambda+d}\), so
\(\A(y)(s)<\lambda+d\). \(\lambda\rightarrow \A(x)(s)\) gives
\(\A(y)(s)\leq\A(x)(s)+d\).
Interchanging \(x\) and \(y\) proves the claim.
\end{proof}

We define the operator $\A_\downarrow : \R^S_{\ge0} \to \R^S_{\ge0}$ corresponding to line~\ref{alg2:u_min}:
for $x \in \R^S_{\ge0}$, $\A_\downarrow(x)(s) \coloneq \min(x(s),\A(x)(s))$. Given $U \in \R^S_{\ge0}$, let $U_0 \coloneq U$ and $U_{i+1} \coloneq \A_\downarrow(U_i)$ for $i \in \mathbb{N}$. As $U_i$ is non-increasing, the limit exists: let $U_\infty := \lim_{i \to \infty} U_i$. For completeness, we prove the following:

\begin{lemma}\label{lem:ovi_cont}
$U_\infty = \A_\downarrow(U_\infty)$.
\end{lemma}
\begin{proof}
By \cref{lem:nonexpansive}, \(\A\) is continuous, and thus, so is
\(\A_\downarrow(x)=\min(x,\A(x))\). Therefore,
\(
U_\infty
 = \lim_{i\to\infty}U_{i+1}
 = \lim_{i\to\infty}\A_\downarrow(U_i)
 = \A_\downarrow(U_\infty).
\)
\end{proof}

\begin{lemma}\label{lem:ovi_aux}
$V \leq U$ implies $U_\infty = V$.
\end{lemma}
\begin{proof}
We argue that $U_i \geq V$ for all $i \in \mathbb{N}$ by induction. The base $U_0 \coloneq U \geq V$ holds by assumption. Next, let $U_i \geq V$, we get $\A(U_i) \geq \A(V) = V$. Hence, $\A_\downarrow(U_i)(s) \coloneq \min(U_i(s),\A(U_i)(s)) \geq V(s)$ for all $s \in S$, and thus $U_{i+1} \coloneq \A_\downarrow(U_i) \geq V$. This implies $U_\infty \geq V$.

\cref{lem:ovi_cont} yields $U_\infty = \A_\downarrow(U_\infty)$. By definition of $\A_\downarrow$, we have $U_\infty \leq \A(U_\infty)$. Since \(U_\infty\leq\A(U_\infty)\),
\cref{lem:unique} gives \(U_\infty\leq V\). So, $U_\infty = V$.
\end{proof}

We are now ready to prove \cref{thm:ervi_correct}. The line references in the proof below refer to \cref{algo_ervi}.
\begin{proof}
By the property of $\B$, $L$ converges to $V$ from below, and eventually $\B(L)(s) - L(s) \leq \varepsilon'$ for any $\varepsilon' > 0$. Thus, the while loop in line~\ref{alg2:while_l} always terminates. Line~\ref{alg2:compute_u} then computes $U \gets L + \varepsilon$. We distinguish cases on the relation between $U$ and $V$ at the beginning of the for loop in line~\ref{alg2:for_epsilon}.

\medskip (1) If \(V\not\leq U\), then \(\A(U)\not\leq U\); otherwise the preceding argument would imply \(V\leq U\). As $U_i \leq U$ for all $i \in \mathbb{N}$, we must have $V \not\leq U_i$ and $\A(U_i) \not\leq U_i$ for all $i \in \mathbb{N}$. Therefore, the for loop terminates after $\lceil 1/\varepsilon'\rceil$ iterations.
As $\varepsilon'$ gets decreased, $L$ eventually becomes close enough to $V$ so that $V \leq U := L + \varepsilon$. %

\medskip (2) If $V < U$ (i.e., $V(s) < U(s)$ for all $s \in S$), we argue that, for each $s \in S$, there is $i_s \in \mathbb{N}$ s.t. $U_{i_s+1}(s) < U_{i_s}(s)$. Suppose not, then $U_i(s) = U(s)$ for all $i \in \mathbb{N}$ and $U_\infty(s) = U(s)$. By \cref{lem:ovi_aux}, $U(s) = V(s)$, contradicting $V < U$.

By $U_{i_s+1}(s) := \min(U_{i_s}(s),\A(U_{i_s})(s)) < U_{i_s}(s)$, we obtain $U_{i_s+1}(s) =^{(\star)} \A(U_{i_s})(s)$. We show $\A(U_j)(s) \leq U_j(s)$ for all $j > i_s$ by induction. For $j = i_s+1$, by $U_j \leq U_{j-1}$, we obtain $\A(U_j)(s) \leq \A(U_{j-1})(s) =^{(\star)} U_j(s)$. For $j+1$, $U_{j+1}(s) \coloneq \min(U_j(s),\A(U_j)(s)) = \A(U_j)(s)$ by the inductive hypothesis. Again, $U_{j+1} \leq U_j$ yields $\A(U_{j+1})(s) \leq \A(U_j)(s) = U_{j+1}(s)$ as required.

Now, consider $n \coloneq \max\{i_s \mid s \in S\} + 1$. Because $n > i_s$ for all $s \in S$, we have $\A(U_n)(s) \leq U_n(s)$ for all $s \in S$, i.e., $\A(U_n) \leq U_n$. This $n$ is bounded across rounds: as $U \leq V + \varepsilon$ and $\A_\downarrow$ is monotone, $U_i \leq W_i$ for the iterates $W_i$ of $V + \varepsilon$, which converge to $V$ (\cref{lem:ovi_aux}); so once $U \geq V + \varepsilon/2$, which holds from some round on, every minimal $i_s$ is below the first $n^\ast$ with $W_{n^\ast} < V + \varepsilon/2$. Therefore, as $\lceil 1/\varepsilon' \rceil$ eventually exceeds $n^\ast$, ERVI terminates.

\medskip (3) If $V \leq U$ but $V \not< U$ (i.e., $V(s) = U(s)$ for some $s \in S$), there is no guarantee that $\A(U_n) \leq U_n$ for some $n \in \mathbb{N}$. In the case where the algorithm does not terminate in line~\ref{alg2:terminate}, the for loop in line~\ref{alg2:for_epsilon} terminates after $\lceil 1/\varepsilon'\rceil$ iterations. As $\varepsilon'$ gets decreased and OVI thus keeps applying $\B$ to $L$, $L$ eventually becomes close enough to $V$ so that $V < U := L + \varepsilon$ (case (2)).

\medskip In summary, if ERVI does not terminate by case (3), case (2) eventually happens and thus ERVI terminates. Consider the round resulting in termination (either case (2) or (3)), we have $L \leq V \leq U$ at the beginning of line~\ref{alg2:for_epsilon}. Suppose the algorithm terminates because of $\A(U_n) \leq U_n$ for some $n \in \mathbb{N}$. Since $L \leq V \leq U_n \leq U$ (cf.~\cref{lem:ovi_aux}) and $U := L + \varepsilon$, then $U_n(s_I) - L(s_I) \leq \varepsilon$.
\end{proof}

\section{Optimized Oracles}
\label{app:oracles}

We prove \cref{thm:escape:lp} and additionally provide optimized escape oracles as in \cref{sec:optoracles} for \(\chi^2\) and KL uncertainty sets.

\subsection{Proof of \cref{thm:escape:lp}}
\begin{proof}
    Overview: One can argue by Jensen's inequality \cite{jensen1906fonctions} that the minimal cost of moving all mass away from \(S_{s, \alpha} \setminus T\) to \(T \cap S_{s, \alpha}\) is exactly the above term.
    
    Let \(A \coloneq T \cap S_{s,\alpha}\) and \(B \coloneq S_{s,\alpha} \setminus T\).
    Intuitively, the goal is to shift all mass from \(B\) to \(A\).
    If \(A = \emptyset\), then no distribution with support \(A\) exists, so assume \(A \neq \emptyset\).
    A feasible \(\delta \in \Distr(S)\) must satisfy both \(\delta(s) =0\) for all \(s \in B\) and \(||\delta - \mu||_p \leq \varrho\).
    Such \(\delta\) exists iff the minimum \(L_p\)-distance from \(\mu\) to the set of distributions on support \(A\) is at most \(\varrho\):
    \[
        d^* \coloneq \min_{\delta \in \Distr(A)} || \delta - \mu ||_p \overset{!}{\leq} \varrho.
    \]
    As we need to fix all values over \(B\) to zero, we get:
    \[
        (d^*)^p = \sum_{s \in B} \mu(s)^p + \min_{\delta \in \Distr(A)} \sum_{s \in A} |\delta(s) - \mu(s)|^p.
    \]
    Let \(m \coloneq \sum_{s \in B} \mu(s)\). We claim that \[
        \min_{\delta \in \Distr(A)} \sum_{s \in A} |\delta(s) - \mu(s)|^p = \frac{m^p}{|A|^{p-1}}. \tag{1} \label{eq:min}
    \]
    Define \(x_s \coloneq \delta(s) - \mu(s)\) for \(s \in A\), we have \(\sum_{s \in A} x_s = 1 - (1-m) = m\).
    For any \(\delta \in \Distr(A)\) minimizing \cref{eq:min}, we have $x_s \geq 0$: if some $x_j < 0$, setting $x_j \coloneq 0$ and reducing some $x_i > 0$ by $|x_j|$ preserves the sum while strictly decreasing $\sum |x_s|^p$.
    So, we minimize $\sum_{s \in A} x_s^p$ subject to $\sum_{s \in A} x_s = m$, $x_s \geq 0$. By Jensen's inequality:
    \[
        \frac{1}{|A|} \sum_{s \in A} x_s^p \geq \left( \frac{1}{|A|} \sum_{s \in A} x_s \right)^p = \left( \frac{m}{|A|} \right)^p,
    \]
    with equality iff all $x_s$ are equal.
    Hence, $\sum_{s \in A} x_s^p \geq m^p / |A|^{p-1}$ is attained by $x_s = m/|A|$.
    Substituting back:
    \[
        (d^*)^p = \sum_{s \in B} \mu(s)^p + \frac{m^p}{|A|^{p-1}}.
    \]
    Therefore, \(\exists \delta \in \mathcal{P}(s,\alpha).\, \supp(\delta) \subseteq T\) holds iff \(T \cap S_{s, \alpha} \neq \emptyset\) and $d^* \leq \varrho$.
\end{proof}

\subsection{Escape Oracle for \(\boldsymbol{\chi^2}\) uncertainty sets.}
\begin{lemma}
\label{thm:escape:chi2}
For Pearson \(\chi^2\) uncertainty sets:
\[
\mathcal{P}(s,\alpha)\coloneq
\{\delta\in\Distr(S)\mid
\supp(\delta)\subseteq S_{s,\alpha},\
d_{\chi^2}(\delta,\mu)\leq\varrho\},
\]
where \(\mu \coloneq \bar{\delta}_{s,\alpha}\) is the nominal distribution, \(\supp(\mu)=S_{s,\alpha}\), \(\varrho\in\R_{\geq0}\) is the radius, and
\[
d_{\chi^2}(\delta,\mu)
\coloneq
\sum_{s'\in S_{s,\alpha}}
\frac{(\delta(s')-\mu(s'))^2}{\mu(s')}.
\]
Then, \(\exists\delta\in\mathcal{P}(s,\alpha).\
\supp(\delta)\subseteq T\) iff
\(T\cap S_{s,\alpha}\neq\emptyset\) and
\[
\frac{\mu(S_{s,\alpha}\setminus T)}
     {\mu(T\cap S_{s,\alpha})}
\leq\varrho.
\]
\end{lemma}
\begin{proofsketch}
    Apply the information processing inequality for \(f\)-divergences \cite{DBLP:journals/tit/LieseV06}.
\end{proofsketch}

\subsection{Escape Oracle for KL uncertainty sets.}
\begin{lemma}
\label{thm:escape:kl}
For (forward) KL uncertainty sets:
\[
\mathcal{P}(s,\alpha)\coloneq
\{\delta\in\Distr(S)\mid
\supp(\delta)\subseteq S_{s,\alpha},\
d_{\mathrm{KL}}(\delta,\mu)\leq\varrho\},
\]
where \(\mu \coloneq \bar{\delta}_{s,\alpha}\) is the nominal distribution, \(\supp(\mu)=S_{s,\alpha}\), \(\varrho\in\R_{\geq0}\) is the radius, and
\[
d_{\mathrm{KL}}(\delta,\mu)
\coloneq
\sum_{s'\in S_{s,\alpha}}
\delta(s')\log\frac{\delta(s')}{\mu(s')},
\]
with \(0\log 0\coloneq0\).
Then, \(\exists\delta\in\mathcal{P}(s,\alpha).\
\supp(\delta)\subseteq T\) iff
\(T\cap S_{s,\alpha}\neq\emptyset\) and
\[
-\log\mu(T\cap S_{s,\alpha})\leq\varrho.
\]
\end{lemma}

\begin{proofsketch}
    Apply the chain rule for relative entropy \cite[Theorem~2.5.3]{DBLP:books/daglib/0016881}.
\end{proofsketch}

\onecolumn

\section{Implementation of the Sound Robust Operator}
\label{app:implementation}

Listing~\ref{lst:sound-robust-op} provides the complete Julia
implementation of the sound robust operator used in our experiments.

\begin{lstlisting}[
  style=aaai-julia,
  caption={Julia implementation of the sound robust operator.},
  label={lst:sound-robust-op}
]
# Workspace memory re-used at each iteration.
mutable struct SoundRobustOpWorkspace
    # Whether each state is a zero-reward state.
    zero_reward::BitVector
    # Next two: State-action pairs laid out in int vectors. Vectors below refer to this.
    action_state::Vector{Int}
    action_index::Vector{Int}
    # Maps a state to those state-action pairs whose escape status may be affected when that state leaves T.
    affected_actions::Vector{Vector{Int}}
    # Vector for storing q_x(s,\alpha).
    q::Vector{Float64}
    # Vector for storing v.
    v::Vector{Float64}
    # BitVector for storing T.
    in_T::BitVector
    # Stores state-action pairs ordered by their q_x(s,\alpha)-values.
    ordered_actions::Vector{Int}
    # List of state-action pairs that might currently witness an escape in line 7.
    pending::Vector{Int}
    # Prevents the same state-action pair from occurring in pending more than once.
    queued::BitVector
end

# Helper: Add a state-action pair to the worklist unless it is already queued.
@inline function _add_pending!(workspace::SoundRobustOpWorkspace, state_action::Int)
    workspace.queued[state_action] && return
    push!(workspace.pending, state_action)
    workspace.queued[state_action] = true
end

function sound_robust_op(
    mdp::MDP,
    x::Vector{Float64},
    workspace::SoundRobustOpWorkspace,
)
    # Initialize q_x and v.
    q = workspace.q
    v = workspace.v
    fill!(v, 0.0)
    
    # Compute all robust continuation values.
    for state_action in eachindex(q)
        s = workspace.action_state[state_action]
        aidx = workspace.action_index[state_action]
        # Oracle call (O1).
        q[state_action] = inf_expected_value(mdp.transitions[s][aidx], x)::Float64
        # Assign max to v for states outside Z.
        if !workspace.zero_reward[s]
            v[s] = max(v[s], q[state_action])
        end
    end
    # Add rewards to each state value we assigned.
    for s in eachindex(mdp.transitions)
        if !workspace.zero_reward[s]
            v[s] += mdp.state_rewards[s]
        end
    end
    
    # Line 5: Prepare state-action pairs and sort them by q_x-value.
    empty!(workspace.ordered_actions)
    for state_action in eachindex(q)
        # State-action pair must be in Z and have a q_x value >0.
        workspace.zero_reward[workspace.action_state[state_action]] && q[state_action] > 0.0 || continue
        push!(workspace.ordered_actions, state_action)
    end
    sort!(workspace.ordered_actions; by=state_action -> q[state_action])
    
    # T starts with all zero-reward states. This code maintains T incrementally, so it does not explicitly rebuild it (as in line 6).
    copyto!(workspace.in_T, workspace.zero_reward)
    # Empty queues.
    fill!(workspace.queued, false)
    empty!(workspace.pending)
    
    # Walk through ordered_actions descending (line 5).
    while !isempty(workspace.ordered_actions)
        λ = q[workspace.ordered_actions[end]]
    
        # At this point, it is already true that T = {s ∈ Z | v(s) < λ}.
    
        # Add the state-action pairs whose q_x-value becomes eligible at the current λ.
        while !isempty(workspace.ordered_actions) && q[workspace.ordered_actions[end]] == λ
            _add_pending!(workspace, pop!(workspace.ordered_actions))
        end
    
        while !isempty(workspace.pending)
            state_action = pop!(workspace.pending)
            workspace.queued[state_action] = false
            s = workspace.action_state[state_action]
            
            # Check whether s λ-escapes T using this action.
            workspace.in_T[s] || continue
            q[state_action] >= λ || continue
            aidx = workspace.action_index[state_action]
            # Oracle call (O2): can_stay_in_set(transition, T) is true iff nature can choose an admissible distribution whose support is contained in T.
            can_stay_in_set(mdp.transitions[s][aidx], workspace.in_T) && continue
            
            # s indeed λ-escapes T using this action
            # Line 8: promote s and remove it from T
            v[s] = λ
            workspace.in_T[s] = false
            
            # Removing s from T may make predecessors newly witness λ-escapes, so (re)consider them.
            for predecessor in workspace.affected_actions[s]
                p = workspace.action_state[predecessor]
                # Check simple preconditions for being a λ-escape.
                workspace.in_T[p] || continue
                q[predecessor] >= λ || continue
                _add_pending!(workspace, predecessor)
            end
        end
    end
    
    return v
end

# Workspace construction and preprocessing.
function SoundRobustOpWorkspace(mdp::MDP)
    n = length(mdp.transitions)
    action_state = Int[]
    action_index = Int[]
    affected_actions = [Int[] for _ in 1:n]
    
    # Create index of state-action pairs and affected_actions.
    for s in 1:n, aidx in eachindex(mdp.transitions[s])
        state_action = length(action_state) + 1
        push!(action_state, s)
        push!(action_index, aidx)
        for t in mdp.transitions[s][aidx].base_support
            push!(affected_actions[t], state_action)
        end
    end
    
    num_actions = length(action_state)
    ordered_actions = Int[]
    pending = Int[]
    sizehint!(ordered_actions, num_actions)
    sizehint!(pending, num_actions)
    return SoundRobustOpWorkspace(
        BitVector(mdp.state_rewards .== 0.0),
        action_state,
        action_index,
        affected_actions,
        zeros(num_actions),  # q
        zeros(n),            # v
        falses(n),           # in_T
        ordered_actions,
        pending,
        falses(num_actions), # queued
    )
end

sound_robust_op(mdp::MDP, x::Vector{Float64}) =
    sound_robust_op(mdp, x, SoundRobustOpWorkspace(mdp))
\end{lstlisting}

\end{document}